\documentclass[12pt,twosided]{amsart}  %leqno =  numeracion de las formulas a la izquierda no a la derecha 
                                            
\usepackage{amsmath,amscd,amssymb,amsfonts, mathrsfs}
\usepackage{mathdots}
\usepackage[all]{xy}
\usepackage[usenames,dvipsnames]{xcolor}

\newcommand{\C}{{\mathbb C}}

\newcommand{\F}{{\mathbb F}}

\newcommand{\Q}{{\mathbb Q}}
\newcommand{\R}{{\mathbb R}}

\newcommand{\Z}{{\mathbb Z}}
\newcommand{\Aut}{\operatorname{Aut}}
\newcommand{\End}{\operatorname{End}}
\newcommand{\Hom}{\operatorname{Hom}}
\newcommand{\gr}{\operatorname{Gr}}

\newcommand{\rank}{\operatorname{rank}}
\newcommand{\Ker}{\operatorname{Ker}}
\newcommand{\im}{\operatorname{Im}}
\newtheorem{thm}{Theorem}
\newtheorem{lem}[thm]{Lemma}
\newtheorem{cor}[thm]{Corollary}
\newtheorem{prop}[thm]{Proposition}
\newtheorem{remark}[thm]{Remark}

\newtheorem{defn}[thm]{Definition}

\def\pf{\noindent{\it Proof. }}
\def\qed{\rm Q.E.D.}

\begin{document}

\title[VMHS of type $(1,b,b,1)$ and Limit Mixed Hodge Structures]{Variation of polarized Hodge structures of type $(1,b,b,1)$
\\
and Limit (polarized) Mixed Hodge Structures}
 %\title{for}
\thanks{{ Mathematics Subject Classification (MSC2020): 14D07 ~(primary),~14J32,~14C30,~14Q15, 32G20.}}
\author[Pedro L. del Angel Rodriguez and Isidro Nieto Baños]{Pedro L. del Angel R. ~~~~\and Isidro Nieto Ba\~nos}
%\thanks{ } 
\email{\tt ~luis@cimat.mx, ~rnietobanos@gmail.com } 
\address{ CIMAT, A.C., Jalisco, S/N, Guanajuato,~Gto.,~Mexico and ~C.P.~36250,~Yerbabuena Guanajuato,~Gto.,~Mexico.}

\begin{abstract}
Given an integral lattice $\mathrm H_\Z$ and a collection of non-negative integers $\{h^{p,q}\}$ satisfying $h^{p,q}=h^{q,p}$, $h^{p,q}=0$ unless $p+q=k$ and $\sum h^{p,q}=\rank (\mathrm H)$, one can construct the \emph{period domain} $D$ classifying the variations of $Q$--polarized Hodge structures of weight $k$ and Hodge numbers $\{h^{p,q}\}$ for a non-degenerate bilinear form $Q$ defined on $\mathrm H_\Z$ which extends to the vector space  $ \mathrm H_{\C}=H\otimes_{\mathrm Z}\C$. In this paper, we shall study period domains associated to variations of PHS of weight 3 and type $(1,b,b,1)$ with polarization given by a non-degenerate quadratic form defined by
\begin{align*}
Q=\begin{pmatrix}
0 & J_n \cr
-J_n & 0
\end{pmatrix}
\end{align*}
where $J_n$ is the antidiagonal $n\times n$ matrix with $1$'s in its antidiagonal entries and zeros everywhere else. ~We define a stratification of the horizontal tangent space of the compact dual $\check{D}$, compute the dimensions of the different strata as well as the Limit (Polarized) Mixed Hodge Structures associated, via the Monodromy Weight Filtration, to any nilpotent matrix of a given stratum and  moreover prove the existence of an integral basis adapted to the weight filtration and preserving the bilinear form $Q$. 
\end{abstract} 

\maketitle
\date{}

\section{Introduction}
\label{sec:intro}
Given an integer $k$ and a non-degenerate bilinear form $Q$ (symmetric if $k$ is even, skew symmetric if $k$ is odd) defined on an integral Lattice $\mathrm H_\Z$, let $R=\Q,\R$ or $\C$ and define
$\mathrm H_R=\mathrm H_{\Z}\otimes R$. 
\\ \\
Remember that a Hodge structure on $\mathrm H_\C$ of weight $k$ is a decreasing filtration 
\[
F^\bullet: 0\subset\dots\subset F^{p+1}\subset F^p\subset F^{p-1}\subset\dots\subset \mathrm H_\C
\]
such that 
\begin{align}\label{eq:complementary}
\mathrm H_\C & =F^p\oplus\overline{F^{k-p+1}}\quad \text{for all } p.
\end{align}
The Hodge structure above admits a polarization given by $Q$ if
\begin{align} \label{eq:positive}
Q(F^p,F^{k-p+1}) & = 0\quad \text{for all } p \quad
\text{and} \quad
Q(Cv,\overline v)  >0 \quad \text{for all } v\in \mathrm H_\C, v\ne 0,
\end{align}
where one sets $Cv=i^{p-q}v$ if $v\in \mathrm H^{p,q}$ and $\mathrm H^{p,q}:=F^p\cap \overline{F^q}$ for all $p,q$ such that $p+q=k$ (see \cite{deligne2}). Observe that the condition $Q(Cv,v)>0$ whenever $v\ne 0$ implies that $F^p\cap\overline{F^{k-p+1}}=\{0\}$ for all $p$. In particular, since their dimensions are complementary, the positivity condition in equation (\ref{eq:positive}) implies condition (\ref{eq:complementary}).
\\ \\
For a collection of non-negative integers $\{h^{p,q}\}$ satisfying $h^{p,q}=h^{q,p}$, $h^{p,q}=0$ unless $p+q=k$ and $\sum h^{p,q}=\dim_\R \mathrm H_\R$, one can construct the \emph{period domain} $D$ classifying the variations of $Q$--polarized Hodge structures of weight $k$ and Hodge numbers $\{h^{p,q}\}$ as follows (see \cite{griffiths5} and \cite{Sch}):
\\
%The polarized Hodge structures ( PHS for short) built on $H_\Z$ with polarization given by $Q$ can be parametrized, following \blue{[\cite{griffiths5}]} %, [CMP],\blue{[\cite{deligne2}],[Dem]},  [GGK] \blue{and others}, 
{\footnotesize
\[
D=\left\{ 0\subset\dots\subset F^{p+1}\subset F^p\subset F^{p-1}\subset \dots\subset \mathrm H_\C\; {\Large \Big|} \begin{matrix}
 & \dim F^p=\sum_{i\ge p}h^{i,k-i} & \text{for all p}, \cr \cr
& Q(F^p, F^{k-p+1})=0 & \text{for all } p, \cr\cr
& Q(Cv,\overline{v})>0 & \text{for all } v\in\mathrm H_\C, v\ne 0.
\end{matrix}
\right\}
\]
}
It is not difficult to see that $D$ is an open set in
\\
\[
\check{D}=\left\{ 0\subset\dots\subset F^{p+1}\subset F^p\subset F^{p-1}\subset \dots\subset \mathrm H_\C\; \Big| 
\begin{matrix}
 & \dim F^p=\sum_{i\ge p}h^{i,k-i} & \text{for all p}, \cr 
& Q(F^p, F^{k-p+1})=0 & \text{for all } p
\end{matrix}
\right\}
\]
\\
in the analytic topology of $\check{D}$. 
\\ 

Set $G_R=\Aut_R(H_R,Q)$ and as usual, the Tangent space of $G_R$ at the identity is identified with the Lie Algebra
\[
\mathfrak g_R = \End_R(H_R,Q).
\]
Observe that $A\in G_R$ if and only if $\;^tAQA=Q$, whereas $B\in\mathfrak g_R$ if and only if $\;^tBQ+QB=0$. 
\\ \\
In this paper we will consider period domains associated to variations of PHS of weight $k=3$ and of type $(1,b,b,1)$.
\\ \\
A point  $F^{\bullet} \in \check{D}$ is then given by a filtration  $\{0\}\subset F^3\subset F^2\subset F^1\subset F^0= H_{\C}$ such that
$\dim F^3=1$, $\dim F^2=b+1$, $\dim F^1=2b+1$, $\dim F^0=2b+2=2n$ and

\begin{align*}
Q(F^3, F^1) & = 0 \quad \iff F^1=(F^3)^{\perp}\cr
Q(F^2, F^2) & = 0 \quad \iff F^2 = (F^2)^{\perp}\cr
\end{align*}
whereas a point $F^\bullet \in D$ also satisfies $Q(Cv,\overline{v})>0$ whenever $v\in\mathrm H_\C\backslash\{0\}$.
\\ \\
We will be concerned with variation of PHS with polarization given by the following non-degenerate quadratic form

\begin{align*}
Q=\begin{pmatrix}
0 & J_n \cr
-J_n & 0
\end{pmatrix}
\end{align*}
where $J_n$ is the antidiagonal $n\times n$ matrix with $1$'s in its antidiagonal entries and zeros everywhere else, i.e.
\[
J_n=\begin{pmatrix}
0 & \dots  & 1 \cr
\vdots &\iddots & \vdots \cr
1 &  \dots & 0
\end{pmatrix}
\]

\S 2  and \S 
3 are devoted to the description of the tangent space of $\check{D}$, denoted by $ \mathfrak n $, obtained by fixing a standard flag.~Some other properties  of the powers  of a nilpotent  matrix   $ N=\begin{pmatrix} A & 0 \cr C & D\end{pmatrix}\in\mathfrak n$ given in terms of its block matrices $A,C,D$ are stated and proved.~In \S 3, the  well-known horizontal tangent space $\mathfrak n_h$ of  $\check{D}$ at a symplectic flag $F_0^{\bullet}$  is  described explicitely. Some special but very important properties of the elements of $\mathfrak n_h$ are stated and proved  such as an upper bound on the rank of the powers of $N$ and some other related properties, when the index of nilpotency is less than or equal to 4. In \S 4 we introduce a stratification of the horizontal tangent space which depends of the index of nilpotency of $N$ and $ r-1= \operatorname{rank}(C)$ and compute the dimensions of the different strata, which depend strictly on $n$ and $r$. In \S 5 we study the LMHS arising for every stratum of $\mathfrak n_h$, moreover in  theorem \ref{thm:LMHS} we state and prove  for each of the elements of the stratum of $\mathfrak n_h$  a description of the weight filtration as well as the type of  the PHS and the previous description is then rephrased using the notion of {\it  coupled Jordan blocks} (see definition \ref{def:couple}). In \S 6  by considering in $\mathfrak n_h $  a cone of  matrices $ N \in \mathfrak n_h $ with a nontrivial representation $N = \mu N_0 + N_1$  two examples are constructed, namely for $n=3$  of  matrices such that none of them lie in $\mathfrak n_h$ but their sum lies on the cone contained in $\mathfrak n_h $, both  commuting with each other showing that  the cone can contain not only lines but a discrete number of points. In  \S 7, we prove the existance of an integral basis adapted to the weight filtration arising for each strata found  in the stratification constructed in \S 4 and preserving  the bilinear form $Q$. 
  %= pie de notas

\section{\label{sec:SymplecticFlag} Symplectic flag variety associated to VHS of type $(1,b,b,1)$.}

Keeping the notation of the introduction, consider $V=\C^{2n}$, together with the symplectic bilinear form $Q(X,Y)= XQ\,^tY$  where $X$ and $Y$ are written as row vectors. Let $\mathbb F$ be the \emph{symplectic flag variety}

\[
\mathbb F= \left\{ F^3\subset F^2\subset V \; |\; \dim F^3=1, \dim F^2 = n \;\text{and } Q(F^2,F^2)=0\right\}.
\]

One can also consider the {\it symplectic grasmannian} of maximal isotropic subspaces in $V$

\[
\operatorname{SpGr}(n, V)=\left\{ F^2\subset V\; | \dim F^2 = n \;\text{and } Q(F^2,F^2)=0\right\}\subset \operatorname{Gr}(n,V).
\]
\\
Then one gets a fibration (remember $b=n-1$)

\begin{eqnarray}\label{fibration}
\mathbb P^b\longrightarrow \mathbb F\longrightarrow \operatorname{SpGr}(n, 2n).
\end{eqnarray}
\\
It is well know that $\operatorname{SpGr}(n, 2n)\cong G_\C/P$ where, as before,  $G_\C= \operatorname{Aut}_\C(H_\C,Q)$ and $P=\operatorname{Stab}_{G_\C}(W)$ for a fixed maximal isotropic space. Let $\{e_1,\dots, e_{2n}\}$ be the canonical basis on $\C^{2n}$ and, for reasons that will become apparent soon, let us fix the basis $\{v_1,\dots, v_{2n}\}$ given by
\[\begin{matrix}
v_1 & = & \frac{1}{\sqrt{2}}(e_1-i\, e_{2n}),  \hfill{}& \cr
v_j  & = & \frac{1}{\sqrt{2}}(e_j+i\, e_{2n-j+1}) & \forall 1<j\le n, \cr
v_{n+k} & = &i\, \overline{v_{n-k+1}}   \hfill{}       & \forall 1\le k< n, \cr
v_{2n} & = &-i\, \overline{v_1}. \hfill{}&
\end{matrix}
\]
Then the space $F_0^2=<v_1, \ldots, v_n>$, is maximal isotropic and the matrix of the symplectic bilinear form $Q$ with respect to $\{v_1, \dots, v_{2n}\}$ remains the same. From now on, we will 
represent the elements of $\operatorname{End}(V), \operatorname{GL}(V), \operatorname{End}(V,Q)$ and $\operatorname{Aut}(V,Q)$ with respect to the fixed basis $\{v_1,\dots, v_{2n}\}$ unless explicitly stated otherwise.

If we write $M=\begin{pmatrix} A & B \cr C & D \end{pmatrix}$, then $M\in \mathfrak g_\C=\operatorname{End}(H_{\mathbb C},Q)\subset M_{2n}(\C)$ if and only if

\begin{align}\label{tangentSpace}
0 = MQ + Q\, ^tM & = \begin{pmatrix} A & B \cr C & D \end{pmatrix} \begin{pmatrix} 0 & J \cr -J & 0\end{pmatrix} + \begin{pmatrix} 0 & J \cr -J & 0\end{pmatrix} \begin{pmatrix} \,^tA & \,^tC \cr \,^tB & \,^tD \end{pmatrix} \cr\cr
 & = \begin{pmatrix} -BJ & AJ \cr -DJ & CJ \end{pmatrix} + \begin{pmatrix} J\,^tB & J\,^tD \cr -J\,^tA & -J\,^tC \end{pmatrix} \cr\cr
 & = \begin{pmatrix} J\,^tB - BJ & AJ + J\,^tD \cr -J\,^tA-DJ & CJ - J\,^tC \end{pmatrix}.
\end{align}
\\
Now, since $\,^tJ = J$ and $J^2=1\in GL_n(\R)$, then
\begin{align*}
0 = AJ + J\,^tD \Leftrightarrow AJ = -J\,^t D \Leftrightarrow A = -J\, ^tD J,
\end{align*}
whereas
\begin{align*}
0 = -J\,^tA-DJ  \Leftrightarrow -J\,^tA = DJ \Leftrightarrow \,^tA = -J D J \Leftrightarrow A = -J\, ^tD J,
\end{align*}
i.e $A$ is completely determined by $D$, while the conditions
\begin{align*}
J\,^tB - BJ = 0 \hskip0.5cm{} \text{and} \hskip0.5cm{} CJ - J\,^tC = 0
\end{align*}
impose $\frac{n(n-1)}{2}$ conditions on each of the submatrices $B$ and $C$, so
\[
\dim \mathfrak g_\C = 3 n^2 - 2\left(\frac{n(n-1)}{2}\right) = 3n^2 - n^2 + n = 2n^2 + n.
\]

Moreover, $M\in\mathscr P_\C=\operatorname{Stab}_{\mathfrak g_\C}(F_0^2)\Longleftrightarrow M=\begin{pmatrix}A & B \cr 0 & D \end{pmatrix} \in\mathfrak g_\C$, therefore
\[
\dim \mathscr P_\C = 2n^2 - \frac{n(n-1)}{2} = n^2 + \frac{n(n+1)}{2},
\]
thence
\[
\dim \operatorname{SpGr}(n,2n) = 2n^2+n-\left(n^2 + \frac{n(n+1)}{2}\right) = \frac{n(n+1)}{2} = \frac{(b+1)(b+2)}{2}
\]
and so
\[
\dim \F = b + \frac{(b+1)(b+2)}{2}.
\]

Since $F^2\in \operatorname{SpGr}(n, V)$ is maximal isotropic, any flag  $F^3\subset F^2$  in $\F$ can be canonically extended to a flag $F^3\subset F^2\subset \left(F^3\right)^\perp\subset V$. By definition 
\[
Q(\sigma(v),\sigma(w))=Q(v,w)
\] 
for every $v,w\in V$ and for every $\sigma\in G_\C$; therefore the natural action of $G_\C$ on $\F$ extends to an action on the variety 
\[
\check{D} = \left\{ F^3\subset F^2\subset F^1=\left(F^3\right)^\perp\subset V \,|\, \dim F^3=1, \dim F^2 = n \;\text{and } Q(F^2,F^2)=0\right\}.
\]
It is not difficult to see that $\F\cong\check{D}$ and the action of $G_\C$ on them is transitive. Moreover, as usual, the stabilizer of any two flags are conjugate to each other, therefore 
\[
\check{D}\cong\F\cong G_\C/\widetilde{P},
\]
where $\widetilde{P}=\operatorname{Stab}_{G_\C}(F_0^\bullet)$ for a fixed flag $F_0^\bullet$, e.g. for the flag 
\[
F_0^\bullet : F_0^3=<v_1>\subset F_0^2=<v_1,\dots, v_n>\subset F_0^1=\left(F_0^3\right)^\perp=<v_1,\dots, v_{2n-1}>\subset V.
\]
Observe that $F_0^\bullet\in D\subset \check{D}$ due to our choice of the basis $\{v_1,\dots, v_{2n}\}$. Moreover, $M=\begin{pmatrix} A & B \cr C & D\end{pmatrix}\in \operatorname{Stab}_{\mathfrak g_\C}(F_0^\bullet)$ if and only if $M\in \mathfrak g_\C$,
$C=0$ and $A=\begin{pmatrix}
* & * & \cdots & *  \cr
0 & * & \cdots & * \cr
\vdots & \vdots & & \vdots \cr
0 & * & \cdots & *
\end{pmatrix}$. Therefore we can identify the tangent space to $\check{D}$ at $F_0^\bullet$ (or the tangent space to $G_\C/\widetilde{P}$ at the class of $1\in G_\C$) with the Lie algebra  
\[
\mathfrak n = \left\{\begin{pmatrix} A & 0 \cr C & D\end{pmatrix}\, \Big|\, C=J\,^tC J,
A=\begin{pmatrix}
0 & 0 & \cdots & 0 \cr
a_2& 0 & \cdots & 0 \cr
\vdots & \vdots & & \vdots \cr
a_n & 0 & \cdots & 0
\end{pmatrix}
\quad  \text{and} \quad
D=\begin{pmatrix}
0 & \cdots & 0 & 0 \cr
\vdots &  & \vdots & \vdots \cr
-a_n & \cdots & -a_2 & 0 
\end{pmatrix}\right\}.
\]
\ \\ \ \\
Since $A^2=D^2=0$ for  any $N=\begin{pmatrix} A & 0 \cr C & D\end{pmatrix}\in\mathfrak n$, one has \\
\begin{eqnarray} \label{eq:powers}
N^2 = \begin{pmatrix} 0 & 0 \cr CA + DC & 0 \end{pmatrix}, \quad \quad
N^3 = \begin{pmatrix} 0 & 0 \cr DCA & 0 \end{pmatrix}, \quad \text{and}\quad
N^4 = \begin{pmatrix} 0 & 0 \cr 0 & 0 \end{pmatrix} .
\end{eqnarray}

In particular, any element of $\mathfrak n$ is nilpotent of nilpotence degree $k\le 4$. 
\\ 
\section{Horizontal tangent space.} \label{section:hte}
We are interested on those nilpotent elements which satisfy Griffiths transversality for the symplectic flag $F_0^\bullet$, i.e. we are interested in those matrices
$N\in\mathfrak n$ for wich $N(F_0^3)\subset F_0^2$ and $N(F_0^2)\subset F_0^1=(F_0^3)^\perp$. This subspace is called the \emph{horizontal tangent space} of $\check{D}$ at $F_0^\bullet$ and will be denoted by $\mathfrak n_h$. 
\\ 
\begin{remark} \label{rem:product}  
\begin{enumerate}
Let us begin with some easy remarks.
\noindent
    \item[a)] Observe that $DC=(-J\,^tAJ)(J\,^tCJ)= -J\,^t(CA)J$, hence $CA=0$ if and only if
    $DC=0$.
    \item[b)] $CA=0$ if and only if $C\begin{pmatrix}
        0\cr a_2\cr \vdots \cr a_n
    \end{pmatrix}=0$ if and only if $\begin{pmatrix}
        -a_n & \dots & -a_2 & 0
    \end{pmatrix} C=0$ by virtue of remark \ref{rem:product}(a) above.
    \item[c)] $DCA=0$ if and only if $\begin{pmatrix}
        -a_n & \dots & -a_2 & 0
    \end{pmatrix} C \begin{pmatrix}
        0\cr a_2\cr \vdots \cr a_n
    \end{pmatrix}=0$.
\end{enumerate}
\end{remark}

\begin{lem}  \label{lem:HTS}
Let $N=\begin{pmatrix}
    A & 0 \cr
    C & D
\end{pmatrix}\in\mathfrak n$, where
\[
C=\begin{pmatrix} \mathfrak c_1 & \dots & \mathfrak c_n\end{pmatrix}=\begin{pmatrix}
    c_{1,1} & \dots & c_{1,n} \cr
    \vdots & & \vdots \cr
    c_{n,1} & \dots & c_{n,n}
\end{pmatrix}.
\] 
Then $N\in\mathfrak n_h$ if and only if
$\mathfrak c_1=0$.
\end{lem}
\begin{proof}
Let $N=\begin{pmatrix} A & 0 \cr C & D\end{pmatrix}\in\mathfrak n$. Observe that $\overline{F_0^2}=<v_{n+1},\dots, v_{2n}>$ and 
\[
N(v_i)= \begin{pmatrix}
    0 \cr
    \mathfrak c_i
\end{pmatrix}\in \overline{F_0^2}
\]
for all $1<i\le n$, while
\[
N(v_1)= \begin{pmatrix}
    0 \cr a_2 \cr\vdots \cr a_n\cr \mathfrak c_1
\end{pmatrix},
\]
in particular $N(F_0^3)\subset F_0^2$ if and only if $\mathfrak c_1 = 0$, which because of the symmetry $C=J\,^tC J$,
implies that 
\[
C=\begin{pmatrix}
0 & c_{1,2} & \dots & c_{1,n} \cr
\vdots & \vdots &  & \vdots \cr
0 & c_{n-1,2} & \dots & c_{n-1,n} \cr
0 & 0 & \dots & 0
\end{pmatrix},
\]
i.e., $\mathfrak c_j=\begin{pmatrix} c_{1,j} \cr \vdots \cr c_{n-1,j} \cr 0\end{pmatrix}$ for all $2\le j\le n$. Therefore, if $\mathfrak c_1=0$ and $C= J\;^tC J$, 
the condition  that $N(F_0^2)\subset <v_1>^\perp=F_0^1$ is automatic and so $N\in\mathfrak n_h$. \hfill{ }
\end{proof}

\begin{lem}
\label{lem:rankOfPowers}
For any $N\in\mathfrak n$ we have
    \begin{enumerate}
        \item $\operatorname{rank} N^3\le 1$,
        \\
        \item $\operatorname{rank} N^2\le 2$,
        \\
        \item $\operatorname{rank} N = \operatorname{rank} C + 2\operatorname{rank } A$.
    \end{enumerate}
\end{lem} 

\begin{proof}
        (1) Observe that $\operatorname{rank}N^3=\operatorname{rank}DCA$  according to equation (\ref{eq:powers}). But $DCA\ne 0$ if and only if
$\begin{pmatrix}
        -a_n & \dots & -a_2 & 0
    \end{pmatrix} C \begin{pmatrix}
        0\cr a_2\cr \vdots \cr a_n
    \end{pmatrix}\ne 0$ (see remark \ref{rem:product}.c).
    \\
    (2) By equation \ref{eq:powers}, $\operatorname{rank } N^2 = \operatorname{rank } (CA+DC)$.
 But
 \[
 DC = \begin{pmatrix}
        0 & 0 & \dots & 0 \cr
        \vdots & \vdots & & \vdots \cr
        0 & 0 & \dots & 0 \cr
        z_{n,1} & z_{n,2} & \dots & z_{n,n}
    \end{pmatrix}
 \]
 while
 \[
 CA=\begin{pmatrix}
     w_{1,1} & 0 & \dots & 0 \cr
        \vdots & \vdots & & \vdots \cr
     w_{n-1,1} & 0 & \dots & 0 \cr
        w_{n,1} & 0 & \dots & 0
 \end{pmatrix}.
 \]
    \\
    (3) Follows at once since $D=-J\,^tAJ$. \hfill{ }
\end{proof}

\begin{lem}\label{lem:rankN2}
With the same hypothesis as in  lemma \ref{lem:rankOfPowers}:
    If $N^2\ne 0$, then $\operatorname{rank} N^2=2$.
\end{lem}

\begin{proof}
    $\operatorname{rank } N^2<2$ if and only if $DC=0$ or $CA=0$ by the proof of lemma \ref{lem:rankOfPowers}.(2) But
    $AC=0$ if and only if $DC=0$, if and only if $N^2=0$, as already observed in equation \ref{eq:powers}. \hfill{ }
\end{proof}

\begin{cor} \label{cor:N2}
$N^2=0$ if and only if $CA=DC=0$.
\end{cor}

\begin{lem} \label{lem:rankN}
If $N\in\mathfrak n_h$ and
    $N^2=0$ but $A\ne 0$, then $r-1:=\operatorname{rank } C\le  n-2=b-1$.
\end{lem}

\begin{proof}
    As already observed in lemma \ref{lem:rankN2}, $N^2=0$ if and only if $CA=0$. But $CA=0$ if and only if
    \[C\begin{pmatrix}
        0\cr a_2\cr\vdots \cr a_n
    \end{pmatrix}=0\]
    if and only if $\sum_{j=2}^na_j\mathfrak c_j =0$, i.e. if and only if
    $\{\mathfrak c_2,\dots,\mathfrak c_n\}$ is l.d., which proves the claim since for any $N\in\mathfrak n_h$ we have $\mathfrak c_1=0$.
\end{proof}
\ \\
\begin{lem}\label{lem:technical1}
Let $J$ be as before and assume 
\[
C=J\;^tC J= \begin{pmatrix} \mathfrak c_1, \dots , \mathfrak c_n\end{pmatrix}=\begin{pmatrix} \mathfrak c_1'\cr \vdots \cr \mathfrak c_n'\end{pmatrix} \in M_{n\times n}(\mathbb Q)
\] has rank $t$. Further assume
$\{ \mathfrak c_{i_1}, \dots , \mathfrak c_{i_t}\}$ is a linearly independent set of columns of $C$, with $i_1<\dots <i_t$. Then the minor
\[
\left|\begin{matrix} 
c_{n-i_t+1, i_1} & \dots & c_{n-i_t+1, i_t} \cr
\vdots & & \vdots \cr
c_{n-i_1+1, i_1} & \dots & c_{n-i_1+1, i_t}
\end{matrix}\right|\ne 0.
\]
\end{lem}

\begin{proof}
Assume 
\[
\left|\begin{matrix} 
c_{n-i_t+1, i_1} & \dots & c_{n-i_t+1, i_t} \cr
\vdots & & \vdots \cr
c_{n-i_1+1, i_1} & \dots & c_{n-i_1+1, i_t}
\end{matrix}\right|= 0
\]
and let us write 
\[
\widehat{C} = \begin{pmatrix} \widehat{C}_{i_1}, \dots , \widehat{C}_{i_t}\end{pmatrix}=
\begin{pmatrix} 
c_{n-i_t+1, i_1} & \dots & c_{n-i_t+1, i_t} \cr
\vdots & & \vdots \cr
c_{n-i_1+1, i_1} & \dots & c_{n-i_1+1, i_t}
\end{pmatrix}.
\]
Then by assumption, there exist $\alpha_1,\dots \alpha_t$ such that $\sum_{j=1}^t \alpha_j \widehat{C}_{i_j} = 0$, i.e for any $1\le \ell\le t$ we have
\begin{eqnarray}\label{eq:ld}
\sum_{j=1}^t \alpha_j c_{n-i_\ell +1, i_j} = 0.
\end{eqnarray}
On the other hand, for any $1\le k\le n$, $k\not\in\{i_1,\dots, i_t\}$,  there exist
$\beta_1, \dots, \beta_t$ such that $\mathfrak c_k=\sum_{j=1}^t \beta_j \mathfrak c_{i_j}$ by hypothesis. In particular, for any such $k$, we have
\[
\begin{pmatrix} c_{n-i_t+1, k}\cr \vdots \cr c_{n-i_1+1, k}\end{pmatrix} = \sum_{j=1}^t \beta_j \widehat{C}_{i_j}
\]
i.e 
\begin{eqnarray} \label{eq:base}
c_{n-i_j+1, k} = \sum_{\ell=1}^t \beta_\ell c_{n-i_j +1, i_\ell},
\end{eqnarray} 
for all $1\le j\le t$, for any $k\not\in \{i_1,\dots, i_t\}$. But $C=J\;^tCJ$, therefore
\begin{eqnarray}\label{eq:symmetry}
c_{n-\ell+1, m} = c_{n-m+1, \ell}
\end{eqnarray}
for all $1\le m,\ell \le n$. Thence for any $k\not\in\{i_1,\dots, i_t\}$ we have
\begin{align}
\sum_{j=1}^t \alpha_j \, c_{n-k+1, i_j} & = \sum_{j=1}^t \alpha_j \, c_{n-i_j + 1, k} \hskip2.3cm{ } \text{by}\quad (\ref{eq:symmetry})\cr
 & = \sum_{j=1}^t  \alpha_j \left(\sum_{\ell=1}^t \beta_\ell\, c_{n-i_j +1, i_\ell}\right) \quad\text{by}\quad (\ref{eq:base})\cr
 & =  \sum_{j=1}^t  \alpha_j \left(\sum_{\ell=1}^t \beta_\ell\, c_{n-i_\ell +1, i_j}\right) \quad\text{by}\quad (\ref{eq:symmetry})\cr
 & = \sum_{\ell=1}^t \beta_\ell \left( \sum_{j=1}^t  \alpha_j\, c_{n-i_\ell +1, i_j}\right) \cr
 & = 0 \hskip4.8cm{ } \text{by} \quad (\ref{eq:ld}),
\end{align}
which together with (\ref{eq:ld}) implies
$\sum_{j=1}^t \alpha_j \mathfrak c_{i_j} = 0$, contradicting the hypothesis. \hfill{ }
\end{proof}
\ \\
\begin{lem}\label{lem:technical2}
Let $t\le b$ and $W_t:=\{ C\in M_{b\times b}(\mathbb C)\; |\; C=J\; ^t C J\quad\text{and}\quad \rank(C)\le t\}$; where $J$ is a $b\times b$ matrix with 1's in the antidiagonal and zero elsewhere. Then %in what follows we shall define and use { \color{blue} $\gamma_{r,s}  = \frac{r(r+1)-s(s+1)}{2} = \frac{(r-s)(r+s+1)}{2}$. For $ r =b, s=b-t$ then }
\[
 \dim\, W_t= \gamma_t \stackrel{def}{ =} bt -\frac{t(t-1)}{2} = \frac{b(b+1)}{2} - \frac{(b-t)(b-t+1)}{2}.
\]
\end{lem}

\begin{proof}
Since $W_t^0:= \{ C\in M_{b\times b}(\mathbb C)\; |\; C=J\; ^t C J\quad\text{and}\quad \rank(C)=t\}$ is a nonempty (Zariski) open set in $W_t$, it is enough to prove that the quasi-affine variety $W_t^0$ has the aforementioned dimension.
\\
Let $C\in W_t^0$. If we write as before
\[
C=\begin{pmatrix} \mathfrak c_1 & \dots & \mathfrak c_b\end{pmatrix} = \begin{pmatrix} \mathfrak c_1' \cr \vdots \cr \mathfrak c_b'\end{pmatrix} =
\begin{pmatrix} c_{11} & \dots & c_{1b}\cr \vdots & & \vdots\cr c_{b1} & \dots & c_{bb}\end{pmatrix}
\]
 where $\mathfrak c_{i_1}, \dots , \mathfrak c_{i_t}$ are linearly independent columns and $i_1<\dots <i_t$, then $\mathfrak c_{i_1}$ has $b$ independent coefficients, while $\mathfrak c_{i_2}$ has at most $b-1$ independent coefficients, since the property
$C=J\; ^t C J$ implies $c_{b-i_1+1, i_2} = c_{b-i_2+1, i_1}$. Similarly the column $\mathfrak c_{i_3}$ has at most $b-2$ independent coefficients, since by (\ref{eq:symmetry}) one has
$c_{b-i_1+1, i_3} = c_{b-i_3+1, i_1}$ and $c_{b-i_2+1, i_3} = c_{b-i_3+1, i_2}$, etc. In particular $\dim W_t^0\le bt - \frac{t(t-1)}{2}$. On the other hand,  on account of lemma \ref{lem:technical1} and keeping its notation, we have
\[
\det \widehat{C} = \left|\begin{matrix} 
c_{b-i_t+1, i_1} & \dots & c_{b-i_t+1, i_t} \cr
\vdots & & \vdots \cr
c_{b-i_1+1, i_1} & \dots & c_{b-i_1+1, i_t}
\end{matrix}\right|\ne 0.
\]
\\
Now, the minor above involves $\frac{t(t+1)}{2}$ parameters and the condition of being different from zero is an open condition. Observe that any choice of the remaining coefficients of
the submatrix $C'=\begin{pmatrix} \mathfrak c_{i_1},\dots, \mathfrak c_{i_t}\end{pmatrix}$ do not change the rank of $C'$, since $\det \widehat{C}$ remains unchanged. 
\\
Given 
$m\in \{1, \dots b\}\backslash\{ i_1, \dots, i_t\}$, the $b-m+1$-th row of $\widehat{C}$, 
\[
\check{C}_{b-m+1}=\begin{pmatrix} c_{b-m+1, i_1}, \dots, c_{b-m+1, i_t} \end{pmatrix},
\]
which can be chosen arbitrarily, determines the coefficients 
\[
\begin{pmatrix}
c_{b-i_t+1, m} \cr
\vdots \cr
c_{b-i_1+1, m}
\end{pmatrix}
\]
of the $m$-th column of $C$. But $\widehat{C}$ is non-singular, therefore there exist a unique 
\[
\begin{pmatrix}
\gamma_1 \cr
\vdots \cr
\gamma_t
\end{pmatrix}
\]
such that 
\begin{equation}\label{eq:lemma-tech2}
\begin{pmatrix}
c_{b-i_t+1, m} \cr
\vdots \cr
c_{b-i_1+1, m}
\end{pmatrix} = \widehat{C} \begin{pmatrix}
\gamma_1 \cr
\vdots \cr
\gamma_t
\end{pmatrix} =  \sum_{j=1}^t \gamma_j \widehat{C}_j
\end{equation}
\\
Observe that 
\[
\text{\parbox[b][1cm]{\textwidth}{}}
^t
\begin{pmatrix}
c_{b-i_t+1, m} \cr
\vdots \cr
c_{b-i_1+1, m}
\end{pmatrix} J_t = 
\text{\parbox[b][1cm]{\textwidth}{}}
^t
\left(\widehat{C} \begin{pmatrix}
\gamma_1 \cr
\vdots \cr
\gamma_t
\end{pmatrix}\right) J_t=  \sum_{j=1}^t \gamma_j \; ^t \widehat{C}_jJ_t = \sum_{j=1}^t \gamma_j \check{C}_{b-j+1}'.
\]
By hypothesis, $\rank C=t$ and $\{\mathfrak c_{i_1}, \dots, \mathfrak c_{i_t}\}$ are linearly independent, therefore there must exist $\beta_1, \dots, \beta_t$ such that
$\mathfrak c_m=\sum_j \beta_j \mathfrak c_{i_j}$. Equation (\ref{eq:lemma-tech2}) implies $\beta_j = \gamma_j$. In particular, for any $m\not\in\{i_1, \dots, i_t\}$  we have
\[
\,^t\left(\mathfrak c_mJ\right) = \sum_j\gamma_j\;^t \left(\mathfrak c_{i_j}J\right) = \sum_j \gamma_j \mathfrak c_{b-i_j+1}'.
\]
i.e., any choice of the remaining $bt - \frac{t(t-1)}{2} - \frac{t(t+1)}{2}$ coefficients of $C'$ will produce a $C\in W_t^0$, therefore $\dim W_t = bt - \frac{t(t-1)}{2}$ as claimed.
\hfill{ }
\end{proof}
\ \\
Notation: As usual, we will sometimes write $(x_1,\dots, x_{2n})$
instead of $\sum_{j=1}^{2n} x_je_j$.

\section{Stratification of the horizontal tangent space.\label{section:shte}}

Since we are working over the complex numbers, it is well known that there is a map $\operatorname{exp}: \mathfrak g \to G_\C$ and because 
$\mathfrak g = \mathfrak p\oplus\mathfrak n$, where $\mathfrak p$ is the Lie algebra of the group $\operatorname{Stab}_{G_\C}(F_0^\bullet)$, the
image of the restriction $\operatorname{exp}:\mathfrak n_h\to G_\C$ lies away from $\operatorname{Stab}_{G_\C}(F_0^\bullet)$, in particular, for any subspace 
$\mathfrak x<\mathfrak n_h$ one has $\dim \operatorname{exp}(\mathfrak x)=\dim \mathfrak x$.

The following constructions will be useful in the discussion below:
\[
\xymatrix{
    F_0^2\ar[r]^-{T}  & \overline{F_0^2}  & & \overline{F_0^2} \ar[r]^-{L}  & \C \cr
    \sum_{j=1}^n x_jv_j \ar@{|->}[r]  & C\,\text{$\begin{pmatrix}
    x_1 \cr\vdots \cr x_n
\end{pmatrix}$} & &  \sum_{j=1}^n y_jv_{n+j}   \ar@{|->}[r]  & (-a_n,\,\dots\;,-a_2,\;0) \text{$\begin{pmatrix}
    y_1 \cr\vdots \cr y_n
\end{pmatrix}
$}
}
\]
where  $\overline{F_0^2}=<v_{n+1},\dots, v_{2n}>$ as already observed in  Lemma \ref{lem:HTS}.

Keeping the above notation, we will proceed now to stratify the horizontal tangent space and to compute the dimension of the corresponding \textit{strata}. Remember
that for any $N=\begin{pmatrix} A & 0 \cr C & D\end{pmatrix}\in\mathfrak n$ one has $N^4=0$ and moreover $N\in\mathfrak n_h$ if and only if $\mathfrak c_1=0$.
\\ \\
I) Assume $N^3\ne 0$ but $N^4=0$, i.e. $DCA\ne 0$ (see remark \ref{rem:product}). If we define $u_1:=v_1$ and $u_2:=N(u_1)$, then  
\[
f:= L\circ T(u_2)=(-a_n\; \dots\; -a_2\; 0) C \begin{pmatrix} 0 \cr a_2 \cr \vdots \cr a_n\end{pmatrix} \ne 0
\]
by equation \ref{eq:powers}, i.e. $T(u_2)\not\in\Ker(L)$.
\\ \\
If $\operatorname{rank}\begin{pmatrix} \mathfrak c_2, \dots, \mathfrak c_n\end{pmatrix} = r-1\le n-1$, since $T(u_1)=0$, we can extend $\{u_1,u_2\}$ to a basis $\{u_1,\dots, u_n\}$ of $F^2$ in such a way that
\begin{enumerate}
    \item[i)] $N(u_j)\in \overline{F_0^2}$ for every $1< j\le n$ (remember $N(v_j)=
    \begin{pmatrix} 0 \cr \mathfrak c_j\end{pmatrix}=T(v_j)\in \overline{F_0^2}$ for all $2\le j\le n$).
    \item[ii)] $\{T(u_2),\dots , T(u_r)\}$ is a basis of $\im(T)\subset \overline{F_0^2}$.
    \item[iii)] $T(u_k)=0$ for all $r<k\le n$.
    \item[iv)] $L\circ T(u_k) = 0$ for all $k\ne 2$.
\end{enumerate}
Setting $u_{n+i}=N(u_{i+1})$ for $1\le i\le r$ we get
$u_{n+i}\in \overline{F_0^2}\,\,\cap <u_1>^\perp$ and  $L(u_{n+i})=L\circ T(u_{i+1}) = 0$ for all $1< i\le r$, while $L(u_{n+1}) = L\circ T(u_2)\ne 0$. Obviously we can extend the set $\{u_{n+1},\dots, u_{n+r}\}$ to a basis of $\overline{F_0^2} \,\,\cap <u_1>^\perp$. Finally we set $u_{2n}=N(u_{n+1}) = N^3(u_1) = fv_{2n}$. Moreover, after reordering the basis $\{u_1,\dots, u_{2n}\}$, we can associate to any horizontal $N$ with $N^3\ne 0$ and $\operatorname{rank } C=r-1$, a lower triangular matrix in Jordan canonical form consisting of one block of size four, $r-2$ blocks of size two and zeros everywhere else.
\ \\ \ \\
II) Assume $N^2\ne 0$ but $N^3=0$, i.e, $CA+DC\ne 0$ but $DCA=0$. If we define $u_1=v_1$ and $u_2=N(u_1)$ as before, we see immediately that $T(u_2)\ne 0$, because otherwise we will have $CA=0$ and therefore $DC=0$ and hence $N^2=0$, as observed in remark \ref{rem:product}.b). However, under the hypotesis that $DCA=0$, we have that $L\circ T(u_2)=0$ in view of remark \ref{rem:product}.c). On the other hand, since $DC\ne 0$,  there exist a $j>1$ such that $L(\mathfrak c_j)\ne 0$ and hence $L\circ T(v_j)= L(\mathfrak c_j)\ne 0$ for some $2\le j\le n$. Rename this $v_j$ as $u_3$ and observe that  $u_3$ is linearly independent of both, $u_2$ and $u_1$ because $L\circ T(u_1)=L\circ T(u_2)=0$ and in fact $\{T(u_2), T(u_3)\}$ is linearly independent, for the same reason. Under this assumption we must have
$2\le \operatorname{rank} \begin{pmatrix} \mathfrak c_2, \dots, \mathfrak c_n\end{pmatrix} = r-1\le n-1$, in particular $b=n-1\ge 2$ so this case can not occur for Hodge structures of type $(1,1,1,1)$. In the current situation we can extend $\{u_1,u_2, u_3\}$ to a basis $\{u_1,\dots, u_n\}$ of $F^2$ in such a way that
\begin{enumerate}
    \item[i)] $N(u_j)\in \overline{F_0^2}$ for every $1< j\le n$. 
    \item[ii)] $\{T(u_2),\dots , T(u_r)\}$ is a basis of $\im(T)\subset \overline{F_0^2}$.
    \item[iii)] $T(u_k)=0$ for all $r<k\le n$.
    \item[iv)] $L\circ T(u_k) = 0$ for all $k\ne 3$.
\end{enumerate}
Setting $u_{n+i}=N(u_{i+1})$ for $1\le i\le r$ we get
$u_{n+i}\in \overline{F_0^2}\, \,\cap <u_1>^\perp$, therefore $L(u_{n+i}) = L\circ T(u_{i+1}) = 0$ for all $i\ne 2$, while $L(u_{n+2}) = L\circ T(u_3)\ne 0$, hence we can extend the set $\{u_{n+1},\dots, u_{n+r}\}$ to a basis
$\{u_{n+1},\dots, u_{2n-1}\}$ of $\overline{F_0^2} \, \,\cap <u_1>^\perp$. Finally we set $u_{2n}=N(u_{n+2}) = N^2(u_3)$. 
Moreover, after reordering the basis $\{u_1,\dots, u_{2n}\}$, we can associate to any horizontal $N$ with $N^3=0, N^2\ne 0$ and $\operatorname{rank } C=r-1$, a lower triangular matrix in Jordan canonical form consisting of two blocks of size three, $r-3$ blocks of size two and zeros everywhere else.
\ \\ \ \\
III) Assume $N\ne 0$ but $N^2=0$, then $DC=AC=0$, as quoted in corollary \ref{cor:N2}.
\\ 
Let us distinguish two different cases:

\begin{enumerate}
    \item[a)] If $A\ne 0$, we set $u_1=v_1$, 
    $u_2=N(u_1) = \sum_{i=2}^n a_i v_i\ne 0$. Observe that now we have $T(u_1) = 0$ because $\mathfrak c_1=0$, while $T(u_2)=0$ since $CA=0$ and remark \ref{rem:product}.b. Moreover, observe that in this case we have
    \[
    \im(T)\subset\Ker(L),
    \]
    because $CA=0$ if and only if $DC=0$. Therefore, if $\operatorname{rank}(C)=r-1\le n-1$, then
    we can extend $\{u_1, u_2\}$ to a basis $\{u_1,\dots, u_n\}$ of $F^2$ such that
    \begin{enumerate}
        \item[i)] $N(u_j)\in \overline{F_0^2}$ for every $1< j\le n$.
        \item[ii)] $\{T(u_3), \dots, T(u_{r+1})\}$ is a basis of $\im(T)\subset \overline{F_0^2}$.
        \item[iii)] $T(u_k)=0$ for all $r+1<k\le n$.
    \end{enumerate}
\begin{remark} Under the above assumptions we have
\[
r-1=\operatorname{rank } C=\dim \im T\le n-3=b-2.\] 
\end{remark}    

\begin{remark}\label{rem:non-degeneracy}
Since the non-degenerate bilinear form $Q$  is given by 
\[Q(u,v)= \;^tuQv,\] 
the relation $\;^tNQ+QN=0$ characterizing $N\in \mathfrak g_\C$ implies the equality
\ \\
\begin{eqnarray} \label{rem:polarization} 
Q(Nu,v) + Q(u, Nv) = 0 \quad \forall u,v\in H_\C
\end{eqnarray}
for all $N\in\mathfrak g_\C$.
\\ \\
We are assuming at this point that  $N(u_1)=u_2\in F^2\backslash\{0\}$. Since $Q$ is non-degenerate, there exist $v\in\mathrm H_\C$ such that $Q(u_2,v)\ne 0$. Therefore
\\
\[
Q(u_1,N(v))=-Q(N(u_1),v)=-Q(u_2,v)\ne 0
\] 
\\
in virtue of equation (\ref{rem:polarization}). 
\\ \\
But $Q(F_0^3,F_0^1)=Q(F_0^2,F_0^2)=0$, therefore $N(v)\not\in F_0^1$ and  $v\not\in F_0^2$. 
\end{remark}
\ \\
Since $N(v)\not\in F_0^1$, we must have 
\[
N(v) = \sum_{j=1}^{2n}\lambda_j v_{j}
\] 
with $\lambda_{2n}\ne 0$. Moreover, since $N(v_{2n})=0$, we have $N(v\pm\beta v_{2n}) = N(v)$ for any $\beta$, thence we can assume that 
$v={\displaystyle \sum_{j=1}^{2n-1}\alpha_jv_j}$ (possible after subtracting a suitable multiple of $v_{2n}$). Further, for any $w\in F_0^2$ we have 
\begin{align*}
 & N(w)\in F_0^1=<u_1>^\perp, \cr
Q(u_2, v) & = Q(u_2, v \pm w) \quad \text{since} \quad Q(F_0^2, F_0^2)=0,\cr
Q(u_1, N(v\pm w)) & = Q(u_1, N(v)) \pm Q(u_1, N(w)) = Q(u_1, N(v)), 
\end{align*}
therefore, without loss of generality we can assume  $v={\displaystyle \sum_{j=1}^{n-1} \alpha_{n+j} v_{n+j}}$.  Set $u_{n+1} = v$
then  $u_{n+1}\in \overline{F_0^2} \,\,\cap <u_1>^\perp$ by construction, and 
\begin{align*}
\sum_{j=1}^{2n} \lambda_j v_j & = N(v) = N(u_{n+1}) = \begin{pmatrix} A & 0\cr C & D\end{pmatrix} \begin{pmatrix} 0\cr \vdots \cr 0 \cr \alpha_{n+1} \cr\vdots \cr \alpha_{2n-1} \cr 0\end{pmatrix} \cr
& = \begin{pmatrix} 0 \cr \vdots \cr 0 \cr (-a_n \dots -a_2\;  0)\begin{pmatrix} \alpha_{n+1} \cr\vdots \cr \alpha_{2n-1} \cr 0\end{pmatrix}\end{pmatrix} 
    =\begin{pmatrix} 0 \cr \vdots \cr 0 \cr L(u_{n+1})\end{pmatrix}
\end{align*}

i.e., $\lambda_j = 0 \quad \forall j\ne 2n$ and $L(u_{n+1})=\lambda_{2n}\ne 0$ and so $N(v) = \lambda_{2n}v_{2n}$.
\\ \\
Let $u_{n+i}=N(u_{i+1})\in \overline{F_0^2}\,\,\cap <u_1>^\perp$ for $2\le i\le r$.
Since $\dim \Ker(L)= n- 1$, we can extend $\{u_{n+1}, \dots, u_{n+r}\}$ to a basis $\{u_{n+1}, \dots , u_{2n-1}\}$ of $\overline{F_0^2}\,\, \cap <u_1>^\perp$ such that $L(u_{n+1})\ne 0$ (in particular $u_{n+1}\not\in\im(T)$) and $N(u_{n+i}) = 0$ for all $i>2$ since $L(u_{n+i})=0$ for those $i$'s. Finally take $u_{2n}=N(u_{n+1})$. Moreover, after reordering the basis $\{u_1,\dots, u_{2n}\}$, we can associate to any horizontal $N\ne 0$ with $N^2=0$, $A\ne 0$ and $\operatorname{rank } C=r-1$, a lower triangular matrix in Jordan canonical form consisting of $r+1$ blocks of size two and zeros everywhere else.
\\  \\ 
\item[b)] If $A=0$. Then obviously $D=0$ as well. In this case we set again $u_1=v_1$ and therefore $N(u_1)=0$ and the operator $L$ is identically zero. Moreover, $\operatorname{rank}(N)=\operatorname{rank}(C)$, therefore if $\operatorname{rank}(\mathfrak c_2\; \dots\; \mathfrak c_n)= r-1\le n-1$, we can always extend $\{u_1\}$ to a basis $\{u_1, \dots, u_n\}$ of $F^2$ such that
\begin{enumerate}
    \item[i)] $N(u_j)\in \overline{F_0^2}$ for every $1< j\le n$.
    \item[ii)] $\{N(u_2), \dots, N(u_r)\}$ is a basis of
    $\im(N)\subset \overline{F_0^2} \, \,\cap <u_1>^\perp$ .
    \item[iii)] $N(u_k)=0$ for $k=1$ and for $r<k\le n$.
\end{enumerate}
Let $ u_{n+i-1} = N(u_i)$. The existence of a basis $\{u_1, \dots, u_{2n-1}\}$ of
$<u_1>^\perp$, extending the given basis of $F^2$ is trivial, as well as the existence of a basis of $V$ extending that of $<u_1>^\perp$. 
It is also trivial to see that we can renumerate the basis in such a way that the matrix representing $N$ will have $r-1$ blocks of size 2 and zeros everywhere else. 
\end{enumerate}

We summarize the results of this section in the following theorem, which uses graphs to visualize better the relation between the basis adapted to the  Hodge filtration and the action of $N$, the elements of the basis are the points of each graph and the arrows denote the action of $N$ on each basis element. Note that
the action of $N$  on that element of the basis is zero means that no arrow is drawn from that element outwards.

\begin{thm}\label{thm:strata} The horizontal tangent space is a disjoint union of \emph{strata} \\
\[{ \mathfrak n_h= ({\displaystyle \sqcup_{r=0}^{n-1}} \,\mathfrak x_r^3)\sqcup (\sqcup_{r=0}^{n-1} \,\mathfrak x_r^2) \sqcup(\sqcup_{r=0}^{n-1} \,\mathfrak x_r^{1,1}) \sqcup (\sqcup_{r=0}^{n-1} \,\mathfrak x_r^{1,0})
    },\] 
    where
    \begin{enumerate}
    \item the \emph{stratum} 
\[
\mathfrak x_r^3 =\left\{ \begin{pmatrix} A& 0 \cr C & D  \end{pmatrix}\in \mathfrak n_h \;\big|\, DCA\ne 0 \quad\text{and } \operatorname{rank}(C)=r-1 \right\}
\]
is an open set on the subspace
\[
\overline{\mathfrak x_r^3} =\left\{ \begin{pmatrix} A& 0 \cr C & D  \end{pmatrix}\in \mathfrak n_h \;\big|\, \operatorname{rank}(C)\le r-1 \right\}
\]
which depends on $\frac{n(n-1)}{2} - \frac{(n-r)(n-r+1)}{2}+n-1$ independent parameters. Moreover, for any $N\in\mathfrak x_r^3$ there is a basis $\{u_1,\dots, u_{2n}\}$ of
$\mathrm{H}_\C$, adapted to the Hodge filtration $F_0^3\subset F_0^2\subset F_0^1=(F_0^3)^\perp\subset \mathrm{H}_\C$, such that
the action of $N$ on this basis can be described
by means of a diagram like the one below
{\tiny
\[
\xymatrix{
u_1\ar[r]^-{N} & u_2 \ar[r]^-{N} & u_{n+1}\ar[r]^-{N} & u_{2n} \cr
 & u_3\ar[r]^-{N} & u_{n+2} & \cr
 & \vdots & \vdots & \cr
 & u_r\ar[r]^-{N} & u_{n+r-1} & \cr
 & u_{r+1} & u_{n+r} & \cr
 & \vdots & \vdots & \cr
 & u_n & u_{2n-1} &
}
\]
}
 After reordering the basis $\{u_1,\dots, u_{2n}\}$, we can associate to any $N\in\mathfrak x_r^3$ a lower triangular matrix in Jordan canonical form consisting of one block of size four, $r-2$ blocks of size two and zeros everywhere else.
\\
\item The \emph{stratum} 
\[
\mathfrak x_r^{2} =\left\{ \begin{pmatrix} A& 0 \cr C & D  \end{pmatrix}\in \mathfrak n_h \;\big|\, CA+DC\ne 0, DCA=0 \quad\text{and } \operatorname{rank } (C)=r-1 \right\}
\]
is an open set on the subspace
\[
\overline{\mathfrak x_r^{2}} =\left\{ \begin{pmatrix} A& 0 \cr C & D  \end{pmatrix}\in \mathfrak n_h \;\big|\, DCA=0 \quad\text{and } \operatorname{rank}(C)\le r-1 \right\}
\]
which depends on $\frac{n(n-1)}{2} - \frac{(n-r)(n-r+1)}{2}+n-2$ independent parameters. Moreover, for any $N\in\mathfrak x_r^2$ there is a basis $\{u_1,\dots, u_{2n}\}$ of
$\mathrm{H}_\C$, adapted to the Hodge filtration $F_0^3\subset F_0^2\subset F_0^1=(F_0^3)^\perp\subset \mathrm{H}_\C$, such that
the action of $N$ on this basis can be described
by means of a diagram like the one below
{\tiny
\[
\xymatrix{
u_1\ar[r]^-{N} & u_2 \ar[r]^-{N} & u_{n+1} &  \cr
 & u_3\ar[r]^-{N} & u_{n+2}\ar[r]^-{N} & u_{2n} \cr
 & u_4\ar[r]^-{N} & u_{n+3} & \cr
 & \vdots & \vdots & \cr
 & u_{r}\ar[r]^-{N} & u_{n+r-1} & \cr
 & u_{r+1} & u_{n+r} & \cr
 & \vdots & \vdots & \cr
 & u_n & u_{2n-1} &
}
\]
}
As above, we can associate to any $N\in\mathfrak x_r^2$ a lower triangular matrix in Jordan canonical form consisting of two blocks of size three, $r-3$ blocks of size two and zeros everywhere else. 
\item The \emph{stratum} 
\[
\mathfrak x_r^{1,1} =\left\{ \begin{pmatrix} A& 0 \cr C & D  \end{pmatrix}\in \mathfrak n_h \;\big|\, A\ne 0,\quad CA=0 \quad\text{and } \operatorname{rank}(C)=r-1 \right\}
\]
is an open set on the subspace
\[
\overline{\mathfrak x_r^{1,1}} =\left\{ \begin{pmatrix} A& 0 \cr C & D  \end{pmatrix}\in \mathfrak n_h \;\big|\, CA=0\quad \text{and } \operatorname{rank}(C)\le r-1 \right\}
\]
which depends on $\frac{n(n-1)}{2} - \frac{(n-r)(n-r+1)}{2}+n-r$ independent parameters. Moreover, for any $N\in\mathfrak x_r^{1,1}$ there is a basis $\{u_1,\dots, u_{2n}\}$ of
$\mathrm{H}_\C$, adapted to the Hodge filtration $F_0^3\subset F_0^2\subset F_0^1=(F_0^3)^\perp\subset \mathrm{H}_\C$, such that
the action of $N$ on this basis can be described
by means of the diagram shown below
{\tiny
\[
\xymatrix{
u_1\ar[r]^-{N} & u_2  & u_{n+1} \ar[r]^-{N} & u_{2n}   \cr
 & u_3\ar[r]^-{N} & u_{n+2} & \cr
 & \vdots & \vdots & \cr
 & u_{r+1} \ar[r]^-{N} & u_{n+r} & \cr
 & u_{r+2} & u_{n+r+1} & \cr
 & \vdots & \vdots & \cr
 & u_n & u_{2n-1} &
}
\]
}
Once more, we can associate to any $N\in\mathfrak x_r^{1,1}$ a lower triangular matrix in Jordan canonical form consisting of $r+1\le b$ blocks of size two and zeros everywhere else.
\\ \\
\item The stratum
\[
\mathfrak x_r^{1,0} =\left\{ \begin{pmatrix} 0& 0 \cr C & 0  \end{pmatrix}\in \mathfrak n_h \;\big|\,  \operatorname{rank}(C)=r-1 \right\}
\]
is an open set on the subspace
\[
\overline{\mathfrak x_r^{1,0}} =\left\{ \begin{pmatrix} 0& 0 \cr C & 0  \end{pmatrix}\in \mathfrak n_h \;\big|\,  \operatorname{rank}(C)\le r-1 \right\}
\]
which depends only on the parameters of $C$, i.e. $\frac{n(n-1)}{2} - \frac{(n-r)(n-r+1)}{2}$. Moreover, for any $N\in\mathfrak x_r^{1,0}$ there is a basis $\{u_1,\dots, u_{2n}\}$ of
$\mathrm{H}_\C$, adapted to the Hodge filtration $F_0^3\subset F_0^2\subset F_0^1=(F_0^3)^\perp\subset \mathrm{H}_\C$, such that
the action of $N$ on this basis can be described
by means of a diagram shown below
{\tiny
\[
\xymatrix{
u_1 & u_2 \ar[r]^-{N} & u_{n+1}  & u_{2n}   \cr
 & u_3\ar[r]^-{N} & u_{n+2} & \cr
 & \vdots & \vdots & \cr
 & u_r\ar[r]^-{N} & u_{n+r-1} & \cr
 & u_{r+1} & u_{n+r} & \cr
 & \vdots & \vdots & \cr
 & u_n & u_{2n-1} &
}
\]
}
It is also trivial to see that we can renumerate the basis in such a way that the matrix representing $N$ will have $r-1$ blocks of size 2 and zeros everywhere else. 
\end{enumerate}
\end{thm}

\section{\label{norb} LMHS associated to the monodromy weight filtration.}
Given a nilpotent element $N\in\mathfrak g_\Q$ and a  variation of  PHS $ \mathcal{ H}= \{ H_\Z, \{F^\bullet\}, N \}$  of weight 3 and type $(1,b,b,1)$, there is a LMHS associated to this nilpotent element, which admits a canonical weight filtration, called the \emph{ monodromy weight filtration} (MWF for short), uniquely characterized by the properties
\begin{eqnarray}
\left\{ 
\begin{matrix}
(i) & W_{-1}=0 \quad\text{and}\quad W_6= H_\Q, &\\ \\
(ii) & N: W_m\longrightarrow W_{m-2}, \hfill \text{ } &\\ \\
(iii) &  N^k : \gr_{3+k} \to \gr_{3-k} \hfill \text{ } & \text{is an isomorphism for } k=1,2,3.
\end{matrix}
\right.
\end{eqnarray}
\ \\
In other words, the MWF induces
\begin{eqnarray}\label{pares}
\xymatrix{
 \gr_6^W \ar[r]_{N}\ar@/^2pc/[rrr]^{N^3} & \gr_4^W\ar[r]_{N}^{\cong} &\gr_2^W \ar[r]_{N} & \gr_0^W
 }
\end{eqnarray}
and
\begin{eqnarray}\label{impares}
\xymatrix{
 \gr_5^W \ar[r]_{N}\ar@/^2pc/[rr]^{N^2} & \gr_3^W\ar[r]_{N} &\gr_1^W
 }
\end{eqnarray}
where the upper arrows are isomorphisms.
\\ \\
Observe that, in virtue of these isomorphisms, we have
\ \\
\begin{eqnarray} \label{eqn:dimension}
2\dim \gr_0^W +2\dim \gr_1^W + 2\dim \gr_2^W + \dim \gr_3^W = 2b+2=2n.
\end{eqnarray}
\ \\
Our main interest lies in the study of nilpotent orbits for nilpotent endomorphisms $N\in \mathfrak h_h$.
\ \\
In what follows we will keep the notation of the previous sections.
\\ \\

\ \\
We proceed now to determine the possible MWFs  $W_\bullet$ for the LMHS.
\\ 
\begin{remark}
\label{rem:Morrison}
Recall the Donagi-Morrison description of the weight filtration (see for instance \cite{NiDe}, example 6.3.):
\[
\begin{array}{llll}
    W_0 & =\im N^3 ,                     &  W_1 &= \im N^3 + \Ker N \cap \im N^2 ,\cr
    W_2 & = \im N \cap \Ker N + \im N^2, &  W_3  &= \Ker N + \im N^2, \cr
    W_4 & = \im N + \Ker N^2   ,         &  W_5  &= \Ker N^3 ,\cr
    W_6 & = \mathrm{H}_\C .                & &
\end{array}
\]
\end{remark}

\ \\
I) If $N^3\ne 0$, then by theorem \ref{thm:strata}.(1) 
\[
\Ker N \cap \im N^2 = \im N^3
\]
and 
\[ 
\im N + \Ker N^2 = \Ker N^3,
\] 
therefore
$\xymatrix{\Q(-3)=\gr_6^W\ar[r]^{N^3}_{\cong} & \gr_0^W=\Q(0)}$ by lemma \ref{lem:rankOfPowers}, and obviously we have $\gr_5^W=\gr_1^W=0$.
\ \\ \ \\ 
If $N\in\mathfrak x_r^3$, then by theorem \ref{thm:strata}.(2) we have $\dim W_2 = r$, therefore
equation (\ref{pares}) implies
$\xymatrix{\gr_4^W\ar[r]^{\cong} & \gr_2^W}$ are $r-1$ dimensional each. Thence $\dim \gr_3^W = 2(n-r)$  by (\ref{eqn:dimension}).
\ \\ 
Diagram (\ref{pares}) then becomes
\[
\xymatrix{
 \Q(-3) \ar[r]_{N}\ar@/^2pc/[rrr]^{N^3} & L(-1)\ar[r]_{N}^{\cong} & L \ar[r]_{N} & \Q(0),
 }
\]
where $L$ is a polarized Hodge structure of weight 2 and dimension $r-1$.
But 
\[
F^2\cap \im N = <N(e_1)>
\]
while
$W_2=\im N\cap\Ker N + \im N^2\subset U$, by the discussion on (I) of section \S\ref{section:shte}. This 
implies
that $F^2\cap W_2=0$, hence
$L$ is of type $(0,r-1,0)$. 
\\ \\
If $r=n$, then $Gr_3^W=0$ and there is nothing to discuss in this case. If $r<n$, then $W^3=\Ker N^2$ and so $F^3\cap W_3=0$, i.e., $Gr_3^W$ is a polarized Hodge structure of weight 3 and type $(0, n-r, n-r, 0)$.
\\ 
\ \\
 II) If $N^3=0$ but $N^2\ne 0$ then $W_0=\im N^3=0$ while $\im N^2\subset \Ker N$ and $W_5=\Ker N^3=\mathrm{H}_\C$, therefore $W_1= \im N^2$ is 2 dimensional by  lemma \ref{lem:rankN2}. Hence in this case we have
 $\gr_6^W=\gr_0^W=W_0=0$ and  
 diagram (\ref{impares}) becomes \\
 \begin{eqnarray} \label{eqn:eliptica}
\xymatrix{
 E(-2)=\gr_5^W \ar[r]_-{N}\ar@/^2pc/[rr]^{N^2} & Gr_3^W\ar[r]_-{N} & \gr_1^W=E,
 }
\end{eqnarray}
\ \\
where $E$ is a polarized Hodge structure of weight 1 and dimension 2. 
\\ \\
If $\{\overline{u}, \overline{v}\}$ is a basis of $Gr_5^W$, then $N(\overline{u}), N(\overline{v})\in Gr_3^W$ and
$N^2(\overline{u}), N^2(\overline{v})\in Gr_1^W$, therefore the isomorphism
$
\xymatrix{
\gr_4^W\ar[r]^-{N}_-{\cong} & \gr_2^W
}
$
from equation (\ref{pares})
implies
\[
\dim\gr_4^W=\dim\gr_2^W=\operatorname{rank } N -4 = \operatorname{rank } C - 2 = r-3
\]
by lemma \ref{lem:rankOfPowers}.
Observe that once more $W_2\subset U$, therefore $F^2\cap W_2=0$ and $\gr_2^W$ is a Hodge structure of type $(0, r-3, 0)$. As already pointed out in the previous section, this case can not occur if $b=1$.
\\ \\
Finally, $\gr_3^W$ is a Hodge structure of weight $3$ and dimension $2(n-r) +2$ and, similarly to the case $N^3\ne 0$, one has $F^3\cap W_3=0$, therefore $\gr_3^W$
is a polarized Hodge structure of weight 3 and type $(0, n-r+1, n-r+1, 0)$. Observe that in case $r=n$, then $\gr_3^W$ is simply $E(-1)$ by virtue of (\ref{eqn:eliptica}). 
\\ \\
III) If $N^2=0$ but $N\ne 0$ we conclude inmediately that
\[
\gr_6^W=\gr_0^W=\gr_5^W=\gr_1^W=0
\]
since
\[
N^3:\gr_6^W\to \gr_0^W \quad\quad\text{and}\quad\quad N^2: \gr_5^W\to \gr_1^W
\] 
are isomorphisms. In particular we have 
\ \\
\[
0=W_0=W_1\subset W_2=\im N\subset W_3=\Ker N\subset W_4=W_5=W_6= H_\Q.
\]
\\ 
Then, the isomorphism from equation (\ref{pares}) implies
\[
\gr_4^W=\gr_2^W(-1),
\]
where $\gr_2^W$ is a polarized Hodge structure of weight 2, 
\[
\dim\gr_2^W=\operatorname{rank } N =
\operatorname{rank }C + 2 \operatorname{rank } A = r\pm 1,
\] 
depending on whether $A$ is different from zero or not, as pointed out in lemma \ref{lem:rankOfPowers}.
\\ \\
As in the discussion in (III) of section \S\ref{section:shte}, we shall distinguish two different cases:
\begin{enumerate}
    \item If $A\ne 0$, then $F^2\cap W_2$ is
    one dimensional and therefore $\gr_2^W$
    becomes a polarized Hodge structure of type $(1, r-1, 1)$.
    \item If $A=0$, then $F^2\cap W_2 = 0$
    and $\gr_2^W$ becomes a polarized Hodge structure of type
    $(0,r-1,0)$.
\end{enumerate}
Finally, $\gr_3^W$ is in this case a polarized Hodge structure of weight 3 and dimension $2n- 2(r\pm 1)$, again depending on whether $A\ne 0$ or $A=0$. As for the type of $\gr_3^W$ we have
\\
\begin{enumerate}
    \item If $A\ne 0$, then $F^3\not\subset \Ker N=W_3$, and therefore in this case
    $\gr_3^W$ is of type $(0, b-r, b-r, 0)$. Remember that in this case $r<b$ by lemma \ref{lem:rankN}.
    \item If $A=0$, then $F^3\subset \Ker N=W_3$ but $F^3\not\subset \im N=W_2$, therefore in this case $\gr_3^W$ is of type
    $(1, n-r, n-r, 1)$.
\end{enumerate}
It is interesting to observe that in the last case, if $r=n$ then $\gr_3^W$ is
rigid.
\\ \\
We summarize the result of this section through the following

\begin{thm} \label{thm:LMHS} \ 
    \begin{enumerate}
        \item For any $N\in\mathfrak x_r^3$, the weight filtration satisfies: 
    \begin{itemize}
        \item[a)] $\xymatrix{\Q(-3)=\gr_6^W\ar[r]^{N^3}_{\cong} & \gr_0^W=\Q(0)}$.
        \item[b)] $\gr_5^W=\gr_1^W=0$.
        \item[c)] $\xymatrix{\gr_4^W = L(-1)\ar[r]^-{N}_{\cong} & \gr_2^W=L}$, where $L$ is a PHS of weight 2 and type $(0,r-1,0)$.
        \item[d)] If $n>r$, then $\gr_3^W$ is a PHS of weight 3 and type $(0, n-r,n-r,0)$. Otherwise $\gr_3^W=0$.
   \end{itemize}
   \item For any $N\in\mathfrak x_r^2$, the weight filtration satisfies:
   \begin{itemize}
      \item[a)] $\gr_6^W=\gr_0^W=0$.
      \item[b)] $E(-2)=\gr_5^W\cong \gr_1^W=E$, where $E$ is a PHS of weight 1 and dimension 2.
     \item[c)] $P(-1)=\gr_4^W\cong \gr_2^W=P$, where $P$ is a PHS of weight 2 and type
        $(0,r-3,0)$. In particular,  this case does never occur if $b=1$. \\
      \item[d)] $\gr_3^W$ is a PHS of weight 3 and type 
        $ 
        (0, n-r+1, n-r+1, 0).
        $ 
        Moreover, if $r=n$ then $\gr_3^W=E(-1)$, where
        $E=\gr_1^W$.
    \end{itemize}
    \item For any $N\in\mathfrak x_r^{1,1}$, the weight filtration satisfies:
   \begin{itemize}
    \item[a)] $\gr_6^W=\gr_5^W=\gr_1^W=\gr_0^W=0$.
    \item[b)] $\gr_4^W=\gr_2^W(-1)$, where $\gr_2^W$ is a PHS of weight 2 and type $(1, r-1, 1)$.
    \item[c)] $\gr_3^W$ is a PHS of weight 3 and type $(0, b-r, b-r, 0)$, with $r<b$.
    \end{itemize}
    \item For any $N\in\mathfrak x_r^{1,0}$, the weight filtration satisfies:
  \begin{itemize}
    \item[a)] $\gr_6^W=\gr_5^W=\gr_1^W=\gr_0^W=0$.
    \item[b)] $\gr_4^W=\gr_2^W(-1)$, where $\gr_2^W$ is a PHS of weight 2 and type $(0, r-1, 0)$.
    \item[c)] $\gr_3^W$ is a PHS of weight 3 and type $(1, n-r, n-r, 1)$, with $r\le n$. In particular, if $r=n$ then $\gr_3^W$ is rigid.
    \end{itemize}
    \end{enumerate}
    \ \\
    Moreover, if $N,N'\in\mathfrak n_h$ belong to the same strata, they define isomorphic weight filtrations.
\end{thm}

Let us rephrase some of the above results in a different way.

\begin{defn}
\label{def:couple}
Assume $H$ is a pure PHS of weight $n=2m+1$, $Q=\begin{pmatrix} 0 & J\cr -J & 0\end{pmatrix}$, with $J$ as in \S 1. Furthermore, assume $N$ is nilpotent matrix satisfying $\, ^tNQ+QN=0$ with Jordan canonical form 
\[
\begin{pmatrix}
J_1 & 0 & 0 & \dots & 0 \cr
0 & J_2 & 0 & \dots & 0 \cr
\vdots & \vdots & \vdots & & \vdots \cr
0 & 0 & 0 & \dots & J_\ell
\end{pmatrix}
\]
We will say that two Jordan blocks $J_i$, $J_j$ of size $s$, with corresponding $N$--cyclic spaces 
\[
<v, \dots, N^{s-1}(v)> \quad\quad \text{and} \quad\quad<w, \dots, N^{s-1}(w)>
\]
are coupled (with respect to $Q$) if $Q(v,N^{s-1}(w))\ne 0$.
\\ \\
In particular, if $[v]\ne 0\in Gr^F_k$, then $[N^{s-1}(w)] \ne 0\in Gr^F_{n-k}$.
\end{defn}

\begin{remark}
A Jordan block could be coupled with itself.
\end{remark}

In section \ref{section:shte} we already discussed the possible Jordan canonical form of a matrix $N\in\mathfrak n_h$. We will give a different argument here, which emphasizes the coupling phenomena. Remember $N^4=0$ for any matrix in $\mathfrak n$.
\begin{lem} \label{lem:coupled}
For any $N\in\mathfrak n$ and for any $u\in V$ one has $Q(u, N^2(u))=0$.
\end{lem} 

\begin{proof}
Since $N\in\mathfrak n$, for any $u, v\in V$ we have
\[
0 = Q(N(u), v) + Q(u, N(v)).
\]
In particular
\[
0 = Q(N(u), N(u)) + Q(u, N^2(u)),
\]
but $Q(N(u), N(u))=0$ for any $u$, since $Q$ is alternanting. \hfill{ }
\end{proof}

\noindent The next lemma  will later be referred to as  the {\it coupling at the ends.} 
\begin{lem}
\label{lem:F3}
$F^3\subset \Ker N$ if and only if $\im N\subset F^1$.
\end{lem}

\begin{proof}
Assume $F^3=<u>$, then for any $v$ we have
\[
0 = Q(N(u), v) + Q(u, N(v)).
\]
Since $Q$ is non-degenerate the claim follows. \hfill{ }
\end{proof}

\subsection*{Jordan canonical forms revisited:}
\ \\ 
Since for any $N=\begin{pmatrix} A & 0 \cr C & D\end{pmatrix}\in\mathfrak n$ we have $C=(\mathfrak c_1 \dots \mathfrak c_n)= J\; ^tCJ$ and for any $N\in\mathfrak n_h$ we have $\mathfrak c_1=0$, then for any $N\in\mathfrak n_h$ we can write 
\[
C=\begin{pmatrix}
0 &  & \cr
\vdots & C' & \cr
0 & \dots & 0
\end{pmatrix}
\]
\ \\ 
I) If $N^3\ne 0$, then $\rank N^3=1$, $\rank N^2=2$ and
$\rank N = \rank C' +2$ by Lemma \ref{lem:rankOfPowers}. In this case we can choose a basis $\{u_1\}$ of $F^3$. Since $N^3:Gr^3_F\cong Gr^0_F$, then $N^3(u_1)\in F^0\backslash F^1$, therefore $Q(u_1, N^3(u_1))\ne 0$ and hence $Q(N(u_1), N^2(u_1))\ne 0$ as well by lemma \ref{lem:F3}. In particular the $N$--cyclic space $<u_1, N(u_1), N^2(u_1), N^3(u_1)>$ of dimension 4 corresponds to a Jordan block of size 4, which will be coupled with itself. Observe that 
$\dim \left(F^2\cap \Ker N\right) = n-\rank C'-1= n- (r-1)-1 = n-r$. So we can choose a basis of $\{u_1, u_2=N(u_1), u_3, \dots u_n\}$ of $F^2$ such that for any $j\ge 3$, either $N(u_j)=0$ (for precisely $n-r$ of them) or else $Q(u_j, N(u_j))\ne 0$ (for the remaining $r-2$) because the condition $Q(u, N(u))\ne 0$ is open outside $\Ker\; N$.  In the later case, the $r-2$ Jordan blocks corresponding to the $N$-cyclic spaces $<u, N(u)>$ are coupled with themselves. Therefore there exist one Jordan block of size $4\times 4$ and $r-2$ Jordan blocks of size $2\times 2$, commuting with each other, where $r-1=\rank C'$.
\ \\ \ \\
II) If $N^2\ne 0$ but $N^3=0$, then again $\rank N^2=2$ and $\rank N = \rank C' +2$. In this case there should exist at least one $u$ such that $N^2(u)\ne 0$. Since $Q$ is non-degenerate, there exist $w$ such that $Q(w, N^2(u))\ne 0$, but then 
\[
0 = Q(N(w), N(u)) + Q(w, N^2(u)),
\]
consequently $Q(N(w), N(u))\ne 0$ and $Q(N^2(w), u)\ne 0$ as well for a similar argument. In particular $N^2(w)\ne 0$. Since $w\ne u $ by Lemma \ref{lem:coupled}, then there
 there exist precisely 2 coupled Jordan blocks of size $3\times 3$ (corresponding to the $N$-cyclic spaces $<u,N(u), N^2(u)>$ and $<w, N(w), N^2(w)>$ respectively) and $r-3$ Jordan blocks of size $2\times 2$, commuting with each other, where $r-1=\rank C'$.
\ \\ \ \\
III) If $N\ne 0$ but $N^2=0$, then all non-trivial Jordan blocks are of size $2\times 2$. We have to consider 2 cases:
\\
A) Assume $F^3=<u>\not\subset \Ker N$. Then there exist $w=N(v)\in \im N\backslash F^1\subset F^0\backslash (F^3)^\perp$ by Lemma \ref{lem:F3}. In particular
$Q(u,N(v)) \ne 0$. But $0=Q(u, N(v)) + Q(N(u),v)$, therefore $Q(N(u), v)\ne 0$ as well and the $N$-cyclic spaces $<u, N(u)>$ and $<v, N(v)>$ are coupled. Moreover, since $N(u)\in F^2=(F^2)^\perp$ by horizontality, then $v$ should be in $F^1\backslash F^2$. Observe that $\rank N = \rank C' + 2$,  so there exist 2 coupled Jordan blocks of size $2\times 2$ and $r-1$ Jordan blocks of size $2\times 2$, coupled with themselves and commuting with each other, where $r-1=\rank C'$.
\\
B) Assume $F^3\subset\Ker N$. Then $\rank N=\rank C$ and there exist precisely $\rank C$ Jordan blocks of size $2\times 2$, coupled with themselves and commuting with each other. 

\section{ Additional remarks  to section \ref{norb} }
\label{excoupl}
By considering the subspace $\mathfrak{n_h}$ of $ \mathfrak{n}$, it is natural to consider  a cone of matrices  $N \in \mathfrak{n_h}$ which admit a nontrivial representation $ N = \mu N_0 + N_1$ as this cone has already been introduced by other authors ( see e.g. \cite{GGK}, \cite{GG} or \cite{KS1} ). In this section we consider examples of matrices such that the above given decomposition $ N = \mu N_0 + N_1 $ holds  but
  $N_i \not \in \mathfrak{n_h} $, they commute with each other and additionally satisfy the condition $N \in \mathfrak{n_h} $. This might seem at first glance be very restrictive, but as we shall see,   this might lead to have a discrete number of points in the cone, rather than lines,  belonging to $\mathfrak n_h$, which is to be expected. Another advantage, from the computational viewpoint, resulting from these very special examples, is that we present properties of these special matrices, which might hopefully be generalized to other types of Hodge structures not considered in this paper. In the sequel, ~we  choose a notation which avoids many unnecessary indices.
  
 For that purpose, let us  introduce the following matrices with respecto to the basis $\{v_1,\dots v_6\}$ as in section \S \ref{sec:SymplecticFlag} for the case $n=3$ (or $b=2$).
\[ N \stackrel{def}{=}
\begin{pmatrix}
\tilde A &  0 \cr
\tilde C & \tilde D
\end{pmatrix}=\mu N_0+N_1,
\]
where
\[
N_0 \stackrel{def}{=}
\begin{pmatrix} A &  0
\cr C & D 
\end{pmatrix}
\quad\quad\text{and}\quad\quad
N_1 \stackrel{def}{=}
\begin{pmatrix} A_1&
0 \cr C_1 & D_1 
\end{pmatrix};
\]

\[
A=
     \begin{pmatrix}
      0 & 0 & 0 \cr
      {a_2}& 0 & 0 \cr
      {a_3}& 0  & 0
     \end{pmatrix},
     \quad
  C = \left( \def\objectstyle{\scriptstyle}
       \def\labelstyle{\scriptstyle}
       \vcenter{ \xymatrix @-1.2pc  {
       b &  \cr
c & *+{C'} \cr
d & c  & b
}}
       \right)
       \quad
D=\begin{pmatrix}
0 & 0 & 0 \cr
0 & 0 & 0 \cr
-a_3 & -a_2 & 0
\end{pmatrix}
\]
and
\[
 A_1 =
     \begin{pmatrix}
      0 & 0 & 0 \cr
      {a'_2} & 0 & 0 \cr
      {a'_3} & 0  & 0
     \end{pmatrix},
     \quad
  \quad\text{and}\quad
       C_1 = \left( \def\objectstyle{\scriptstyle}
       \def\labelstyle{\scriptstyle}
       \vcenter{ \xymatrix @-1.2pc  {
       0 &  \cr
1 & *+{C_1'} \cr
0 & 1  & 0
}}
       \right)
       \quad
D_1 =\begin{pmatrix}
0 & 0 & 0 \cr
0 & 0 & 0 \cr
-a'_3 & -a'_2 & 0
\end{pmatrix}
\]
with
\[
C'=\begin{pmatrix}
0 & 0 \cr
f & 0
\end{pmatrix}
\quad\quad ,  \quad\quad
C_1'=\begin{pmatrix}
0 & 0 \cr
f' & 0
\end{pmatrix}.
\]
and $ f, f'$ not both  zero.
\\ \\
 In what follows we will write $ \tilde{a}_2 = \mu a_2 + a'_2, \tilde{e} = \mu e + e' $ and so on. 
 
\noindent {\bf Example 1} For this example in the case of matrices of nilpotency index two, let
$A_1 = D_1=0 $ and let
\[
A= \begin{pmatrix}
      0 & 0 & 0 \cr
      0 & 0 & 0 \cr
      1 & 0  & 0
     \end{pmatrix}
     \quad\quad\text{and}\quad\quad
C_1'  =
\begin{pmatrix}
       0 & 0 \cr
       f' & 0 \cr
     \end{pmatrix}.
\]

I) The transversality condition $N(F^3)\subset F^2$ implies $\mu b=\mu c +1=\mu d=0$, thence $b=d=0$ and $c= \frac{-1}{\mu}$, since we are assuming $\mu\ne 0$. Hence for a given
$N_0$, with $c\ne 0$, there is a unique value of $\mu$ such that $N\in\mathfrak n_h$.
\\ \\
II)     The conditions that the matrices $\{N_i\}$ are both nilpotent of index $2$ and satisfy a commutative relation given by the following 
     \begin{lem}
     \label{lem: ind2}
   The  equations  that the matrices $N_0, N_1$ have index of nilpotency two are: $ C' \cdot \begin{pmatrix}
     a_2 \cr
     a_3
\end{pmatrix} =
C_1 ' \cdot \begin{pmatrix}
     a_2' \cr
     a_3'
\end{pmatrix} = 0 . $~Moreover, the conditions that $N_0 \cdot N_1 = N_1 \cdot  N_0 = 0 $ give the equations $ C' \cdot \begin{pmatrix}
     a_2' \cr
     a_3'
\end{pmatrix} =
C_1 ' \cdot \begin{pmatrix}
     a_2 \cr
     a_3
\end{pmatrix} = 0 $ and the algebraic  equation  $ \mathcal{C} \stackrel{def}{=} c'a_2 -ca_2' + b'a_3 -ba_3' = 0 $. 
 \end{lem}
 \pf This is a direct matrix computation. \qed
\ \\
\ \\
 For the record, these equations are written in the more amenable form:
 \[ C' \cdot \begin{pmatrix}
     a_2' \cr
     a_3'
\end{pmatrix} =  C' \cdot \begin{pmatrix}
     a_2 \cr
     a_3
\end{pmatrix} =  C_1' \cdot \begin{pmatrix}
     a_2' \cr
     a_3'
\end{pmatrix} =  C_1' \cdot \begin{pmatrix}
     a_2 \cr
     a_3
\end{pmatrix} = \mathcal{C}=0 .
\]
Note that these are nine equations in the ten variables $ e,f,g,e',f',g',c',c,b',b $. 
\\ \\
Observe that the equation $\mathcal C$ is trivially true for the chosen values of $N_0$ and $N_1$, together with the nilpotence conditions.
\\ \\
III) We also  require that the \emph{coupling at the ends lemma} condition (see lemma \ref{lem:F3}) is satisfied. If $F^3\not\subset \ker N$,  this  is equivalent to the statement that there exists $\omega, u \in {\C}^6 $ such that
\begin{eqnarray}
\label{eq:ej1}
  \omega = N(u)  \in F^0 \setminus F^1
\end{eqnarray}
where $ {}^t \omega = ( \omega_1, \omega_2,  \ldots, \omega_6), {}^t u  = (u_1, u_2, \ldots, u_6)  $. Explicitely, this means that  $ \omega = \omega_6 v_6 + \sum_{i=1}^5 \omega_i v_i $ with $\omega_6\ne 0$. Remember
$F^3 =  \C <v_1 > $ and $ v_1$ is  the first  element of the polarizable basis introduced in  \S \ref{sec:SymplecticFlag}. As in the introduction to this section, we are to find a decomposition $ N= \mu N_0  + N_1 $ such that :
\begin{eqnarray}
\label{eq:ej1b}
  \omega = N(u) = \begin{pmatrix}
   0 & 0 & 0 & 0 & 0 & 0   \cr
   0  & 0 & 0  & 0  & 0 & 0  \cr
   \mu & 0 & 0 & 0 & 0 & 0 \cr
   0 & 0  & 0 &  0 & 0 & 0  \cr
   0 &  \mu f  + f'  & 0 &  0 & 0  & 0  \cr
   0  & 0  & 0  &  -\mu & 0  & 0  
\end{pmatrix}
\cdot 
\begin{pmatrix}
       u_1 \cr 
       u_2 \cr 
       u_3 \cr 
       u_4 \cr
       u_5 \cr
       u_6
      \end{pmatrix}
      \end{eqnarray}
      which is equal to 
      \[
      \begin{pmatrix}
       0  \cr 
       0 \cr
       \mu u_1 \cr
       0 \cr
       u_2( \mu f + f' ) \cr
       -\mu u_4 
       \end{pmatrix}
       \]

%\begin{eqnarray*}
  %\tilde e \stackrel{def}{=} \mu %e +  e', &  \tilde g
  %%\stackrel{def}{=} \mu g + g',      
  %\cr
  %\tilde{f} \stackrel{def}{=} 
  %\mu f + f'. 
  %\end{eqnarray*}
 \noindent such that  $ \omega_6 = -\mu u_4 \neq 0 $ hence Equation (\ref{eq:ej1b}) admits a non-trivial solution  if  $  \omega_1 = \omega_2 = \omega_4 = 0 $
, $ \omega_3 = \mu u_1$ and  $ u_2( \mu f + f') = \omega_5$. The following simple values  for $c, u_1,u_2, u_4 $ can be proposed: $ c = 1 = u_1= u_2 = u_4$ and also letting $ f = 1, f' = 0 $ which implies that $ \omega_3 = \mu = -1, \omega_4 = \omega_1 = \omega_2 = 0, \omega_5 = 1, \omega_6 = -1$. Therefore there  exist non-trivial decompositions of $N$ as  $ N = \mu N + N_1 $, where both $N, N_1$ do not lie in the horizontal space, but $N$ does.

%%%%%%%%%%%%%%%%%%%%%%%%%%%%%%%%%%%%%%%%%%%%%%%%%%%%%%%%%%%%%%%%%%%%%%%%%%%

\noindent {\bf Example 2} The second and last example is for the case that each $N_i$ is assumed  of nilpotence index equals to three, the commutativity of the matrices is satisfied  and that each matrix satisfies the condition $N_i \not \in  \mathfrak{n_h}$. For this example assume $A, A', D, D'$ be as before and let
\[
A = \begin{pmatrix} 0 & 0 & 0 \cr a_2 & 0 & 0 \cr a_3 & 0 & 0\end{pmatrix}\quad\quad
C  = \begin{pmatrix}
b & e & g \cr
c & f & e \cr
d & c & b
 \end{pmatrix}
 \]
 \[
 A_1 = \begin{pmatrix} 0 & 0 & 0 \cr a_2' & 0 & 0 \cr a_3' & 0 & 0\end{pmatrix}\quad\quad
 C_1 = \begin{pmatrix}
 b' & e' & g' \cr
 c' & f' & e' \cr
 d' & c' & b'
 \end{pmatrix}
\]

We shall state and  prove first a preliminary

\begin{lem} If $N_0N_1=N_1N_0$, then 
\[
 N^3 = 0  \Leftrightarrow D  ( C_1 + \mu C) A_1 = 0 .
\]
\end{lem}
\pf By expanding explicitely:

$ \begin{array}{ccc}
  N^3 = 0   &  \Leftrightarrow  &  3 \mu N_0 N_1  \cdot ( \mu N_0  + N_1) = 0  \\
       &   \Leftrightarrow & \mu N_0^2 N_1 + N_0 N_1^2 = 0 \\
        & \Leftrightarrow   &  \mu N_0^2 N_1   =   -N_0 N_1^2.
    \end{array} $

    By comparing both matrices in the previous equality we obtain:
    
\begin{equation}
 \mu(CAA_1 + DCC_1) = -DC_1A_1 -DD_1C_1
\end{equation}

since $AA_1=DD_1=0$,  the last equality is simplified to :
\begin{equation}
DC_1A_1 = -DCA_1 \mu .
 \end{equation}
 
 Hence by  factorizing $A, A_1$ gives the claim.
 
 \hfill{}\qed
 
 Let $ \eta \stackrel{def}{=} a_2 a_3' + a_2' a_3,  \nu \stackrel{def}{=} a_2 a_2', \tau \stackrel{def}{=} a_3 a_3' $ then 
 \begin{cor} \label{cor:mu}
 \[
  N^3 = 0 \Leftrightarrow \mu = \frac{- (\eta e' + \nu f' + \tau g')}{\eta e + \nu f + \tau g}.
 \]
 
 \end{cor}
 \pf Observe that
 
 \[
  (C_1 + \mu C) A_1 = \begin{pmatrix}
       a_2'( e' + \mu e) + (g' + \mu g)a_3  &  0  & 0  \cr
       a_2'(f' + \mu f) + (e' + \mu e)a_3'  &  0  & 0 \cr
       a_2'(c' + \mu c) + (b' + \mu b) a_3'  &  0  & 0
       \end{pmatrix}
     \]
hence 
\begin{eqnarray*}
D (C_1 + \mu C) A_1 = &  \begin{pmatrix}   
             0 \cr 
             0 \cr
             -a_3 (a_2'( e' + \mu e) + (g' + \mu g)a_3')  -a_2 (a_2'(f' + \mu f) + (e' + \mu e)a_3')
            \end{pmatrix} 
\end{eqnarray*}
and therefore, by the previous lemma,  $N^3=0$ if and only if 
\[
 -a_3 (a_2'( e' + \mu e) + (g' + \mu g)a_3')  -a_2 (a_2'(f' + \mu f) + (e' + \mu e)a_3')= 0.
 \]
 ~By expanding the last expression:~
\begin{eqnarray*}
 0  &  =  & e' \eta + \mu e \eta + \tau ( g' + \mu g) + \nu ( f' + \mu f), \\
 a_3 a_2'e' + \mu a_3 a_2'e + g' \tau  + \mu \tau g  & = & -\nu f' -\mu \nu f - a_2a_3'e' - a_2a_3'e , \\
 \mu ( \tau g + a_3 a_2'e +\nu f  + a_2a_3'e) &  = &  - a_3 a_2' e' - g' \tau - \nu f' -a_2a_3'e' , \\
 \mu ( \tau g + e \eta  + \nu f ) & = & - e' \eta -g' \tau  - \nu f', \\
 \mu  &  =  & \frac{ - e'\eta -\nu f' -g'\tau }{e\eta + \nu f + g \tau }.  
\end{eqnarray*}
\hfill \qed

{\noindent} The relation for commutativity of the matrices is given by the following 
\begin{lem}
\label{lem:cero}
 $ N_0 \cdot N_1 = N_1 \cdot  N_0 $  if and only if  $C_1 ' \cdot \begin{pmatrix}
     a_2 \cr
     a_3
\end{pmatrix} = C' \cdot \begin{pmatrix}
 a_2' \cr
     a_3'
\end{pmatrix}
$ and the equation: $ \mathcal{C}= 0 $ is satisfied.
\end{lem}
\begin{proof}
 This is a straightforward computation since 
 \begin{eqnarray*}
N_0 \cdot N_1 = N_1 \cdot N_0 \Longleftrightarrow  C \cdot A_1 + D \cdot C_1 = C_1 \cdot A + D_1 \cdot C.
\end{eqnarray*}
\hfill{$ $}
\end{proof}

Remember (see equation \ref{eq:powers}) that for any matrix $N\in\mathfrak n$, $N^3=0$ if and only if $DCA=0$, in particular, with the notation as above,
\begin{eqnarray}\label{eq:N03}
N_0^3 = 0 \Longleftrightarrow a_2^2 f + a_3^2g + 2 a_2a_3e = 0 
\end{eqnarray}
and
\begin{eqnarray}\label{eq:N13}
N_1^3=0 \Longleftrightarrow a_2'^2 f' + a_3'^2 g'+ 2e'a_2'a_3' = 0
\end{eqnarray}

The  ``horizontality relation''  (i.e. $N\in\mathfrak n_h$) is given by  
\begin{eqnarray} \label{eq:horizontality}
0 = \mu b + b' = \mu c + c' = \mu d + d' .
\end{eqnarray}

\ \\
Consider the matrices 
\[
A=\begin{pmatrix} 0 & 0 & 0 \cr 1 & 0 & 0 \cr 1 & 0 & 0\end{pmatrix}\quad\quad A_1=\begin{pmatrix} 0 & 0 & 0 \cr 0 & 0 & 0 \cr 1 & 0 & 0\end{pmatrix}
\]
\[
C  = \begin{pmatrix}
b & e & g \cr
c & f & e \cr
d & c & b
 \end{pmatrix}
 \quad\quad
 C_1 = \begin{pmatrix}
 b' & e' & g' \cr
 c' & f' & e' \cr
 d' & c' & b'
 \end{pmatrix}.
\]
Hence $N_0^3=N_1^3=0$ if and only if  equations (\ref{eq:N03}) and (\ref{eq:N13}) take the form
\begin{align*}
0 & = f+ g + 2e \cr
0 & = g' 
\end{align*}
while $N_0N_1=N_1N_0$ if and only if
\begin{align*}
0 & = c'+b'-b \cr
\end{align*}
and
\[
\begin{pmatrix} e' & g' \cr f' & e'\end{pmatrix} \begin{pmatrix} 1\cr 1\end{pmatrix} = \begin{pmatrix} e & g \cr f & e\end{pmatrix} \begin{pmatrix} 0\cr 1\end{pmatrix}
\]
by lemma \ref{lem:cero}.
\\ \\
According to  the \emph{coupling at the ends lemma} ( see  lemma \ref{lem:F3}), we must show that there exists $u, \omega\in\mathbb C^6$ such that 
$N(u)= \omega\not\in F^1$, i.e., $N(u)= \omega = \sum_{i=1}^6 w_iv_i$ with $w_6\ne 0$.
\\ 
Under our choice for  $A, A_1, C$ and $C_1$ we have
\[
N=\mu N_0+N_1 = 
\begin{pmatrix}
0         & 0                  & 0                   & 0 & 0 & 0 \cr
\mu     & 0                  & 0                   & 0 & 0 & 0 \cr
\mu+1 & 0                  & 0                   & 0 & 0 & 0 \cr
0         & \widetilde{e} & \widetilde{g} & 0 & 0 & 0 \cr
0         & \widetilde{f}  & \widetilde{e} & 0 & 0 & 0 \cr
0         & 0                  & 0                   & -\mu-1 & -\mu & 0
\end{pmatrix}
\]
Hence, if $u= \sum_{i=1}^6 u_iv_i$, one has

\begin{equation}
 N(u) = \begin{pmatrix}
     0 \cr
     \mu u_1 \cr 
     (\mu +1) u_1 \cr 
     \widetilde{e} u_2 + \widetilde{g} u_3 \cr
     \widetilde{f} u_2 + \widetilde{e} u_3 \cr
     -(\mu + 1) u_4 - \mu u_5 
\end{pmatrix}
\end{equation}
therefore $-(\mu + 1)u_4 - \mu u_5 = w_6\ne 0$. Using also the relation $ N(u) =\omega $, also the following equations are readily obtained: $ \mu  u_1 = \omega_2, ( \mu +1) u_1 = \omega_3 $ hence if $ \mu + 1 \neq 0 $  then $ u_1 = \frac{\omega_2}{\mu}= \frac{\omega_3}{\mu +1}$.
\\ \\
In this case, we have $\eta = 1, \nu = 0$ and $\tau=1$ (as defined before corollary \ref{cor:mu}), therefore $N^3=0$ if and only if 
${\displaystyle \mu = \frac{-e'}{e+g}}$. In particular $\mu\ne 0$ if and only if $e'\ne 0$. To obtain numerical solutions, let  $ e' = g = 1$ and for example for 
$u_4 = 0, u_5 = -\frac{\omega_6}{ \mu}$. Also $ \mu = -\frac{2}{1-f}, \tilde e = \frac{2}{1-f},  f' = e-1 $, hence $ \tilde f =  -\frac{2f}{1-f}-\frac{f+3}{2} = \frac{(f-3)(f+1)}{2(1-f)}$. Similarly $ \tilde g = \mu = -\frac{2}{1-f}$. It follows that $ \tilde e ^2 -\tilde f \tilde g = 1$. We set $ f = 0$, thus $ \mu = -2$. Then $ u_1 = -\frac{\omega_2}{2} = -\omega_3$. It also follows that $ u_1, u_2, u_3$ are completely fixed, for the above values. It is not so obvious that we can choose the value $ e' = 1$ as stated above, but one can do a more general evaluation for the above given formulas without this assumption and obtain that $ \tilde e ^2 -\tilde f \tilde g = \frac{e'( f-2e' + 1)}{f-1} $, hence by  requiring that $ f \neq 1$ and $ f-2e'+ 1 \neq 0$ we obtain the same conclusion.~A more conceptual proof of this is that the cone generated by $N_0$ and $ N_1$ is not affected by considering  the cone generated by $N_0$ and $ \frac{N_1}{e'}$.

 \newpage
 \hskip-1cm{}\begin{tabular}{|c|c|c|p{7.3cm}|} \hline
  \multicolumn{4}{|c|}{Monodromy Weight Filtration of type (1,b,b,1)}\\ \hline  \multicolumn{1}{|p{1.6cm}|}{\centerline{Nilpotence} \centerline{degree}}  & \multicolumn{1}{|p{1.6cm}|}{rank(N)}  & \multicolumn{1}{c|}{Number of Jordan Blocks}&  \multicolumn{1}{c|}{ Associated Mixed Hodge Structure} \\ \hline 
  
  4   & $n+1$     &  One of size 4 and $b-1$ of size 2 & 
  \begin{minipage}{8cm} 
  $\Q(-3) =\gr_6^W \stackrel{N^3}{\simeq} \gr_0^W = \Q(0) $, \\
  $ \gr_5^W=\gr_1^W = \gr_3= 0$ \\ 
  $ \gr_4^W=L(-1)\stackrel{N}{\simeq} L =\gr_2^W$, \\
   $ L $ is  of weight 2 and  type $(0,r-1,0)$. 
   \end{minipage} \\ \hline
  4    &  $r+1$      & \begin{minipage}{6cm} One of size 4, $r-2$ of size 2 and zero outside. \end{minipage} & 
  \begin{minipage}{8cm} 
  $\Q(-3) =\gr_6^W \stackrel{N^3}{\simeq} \gr_0^W = \Q(0) $, \\
  $ \gr_5^W=\gr_1^W = 0$ \\
  $\gr_3^W$ is of type $(0, n-r, n-r, 0)$. \\
  $L(-1)=\gr_4^W \stackrel{N}{\simeq} \gr_2^W=L$, \\
  $L$ is of type $(0,r-1, 0)$.
   \end{minipage} \\ \hline
  3    &  $r+1$   & \begin{minipage}{6cm} Two of size 3,  $r-3$ blocks of size 2 and zero outside. \end{minipage} &  
  \begin{minipage}{8cm}
  $\gr_6^W = \gr_0^W = 0$ \\
  $\gr_4^W\stackrel{N}{\simeq}\gr_2^W=P $ \\
  of weight 2 and type $(0, r-3,0)$. \\
  $E(-2)=\gr_5^W \stackrel{N^2}{\simeq}\gr_1^W = E$, \\
  $E $ of weight 1 and dimension 2.\\
  $\gr_3^W$ is of type $(0, n-r+1, n-r+1, 0)$.\\
  \end{minipage}  \\ \hline
  2   &  $ r +1\le b$     &  $r+1$ blocks of size 2, zero outside    & 
  \begin{minipage}{7.2cm}
  $ \gr_k^{W} =0 \,\,\text{for} \, \,   k \in \{ 0,1, 5, 6 \},$ \\
   $\gr_3^W = \frac{\ker(N)}{\text{Im}(N)}$ \\
  \underline{Note}: $\exists$ canonical  non-trivial WF: \\
   $0 = W_1 \subset W_2  \subset W_3 \subset W_4 = H_{\Q}$.   
  \\  
   $\dim \gr_3^W = 2(b-r)$ with $r<b$,\\
    $ \gr_2^W = P$ is a HS of weight 2 and type $(1,r-1,1)$. \\ 
    $ \gr_4^W  = P(-1) \stackrel{N}{\simeq} \gr_2^W =W_2 =P$, \\
  $ \gr_3^W = M$ is a HS of weight 3 \\
  and type $(0,b-r,b-r,0)$. \\
  \end{minipage} \\ \hline 
 2   &  $ r-1 $     &  $r-1$ blocks of size 2 and zero outside   & 
  \begin{minipage}{6cm}   
  $\gr_4^W=P(-1) \stackrel{N}{\simeq} \gr_2^W = P$, with $P$  of type $(0,r-1,0) $. \\
    $\gr_3^W $ of type $(1,n-r,n-r,1)$ with $r\le n$. \\
    \end{minipage} \\ \hline
  \end{tabular}

%\end{array}

\section{Existence of Integral Basis associated to Monodromy Weight Filtrations.}

Following \cite{GGK} we are going to show the existence of integral basis adapted to a given (partial) flag under the presence of a unimodular symplectic form. 
\\ 

Assume given an integral lattice $H_\Z$ of rank $r$, a vector space
$V=H_Z\otimes_\Z\Q$ and a unimodular symplectic form $Q$ defined on  $H_\Z$ as in the introduction. We also introduce the following notation:
$H_{\Z}^* \stackrel{def}{=}\Hom_\Z(H_\Z, \Z) $.
\\ 

In \cite{GGK}, they prove the following result, though they do not enunciate it explicitly as a lemma, this is indeed part of the proof of lemma (I.B.2).
\\ \\
\begin{lem}
Fix  an integral representation $\psi:H_\Z\to\Z^r$. If $v\in V$ is not zero, there exists a $\lambda\in\Q$ such that $\lambda v\in H_Z$ and $\psi(\lambda v)=(a_1,\dots,a_r)$ is primitive (i.e., $mcd(a_1,\dots, a_r)=1$). Moreover, if $(b_1,\dots, b_r)\in\Z^r$ satisfies
\[
\sum_k b_ka_k =1
\]
and $f \in H_{\Z}^{*}$
  is given by
\[
f(w)=(b_1,\dots, b_r) \,^t\psi(w)
\]
then there exists an $h\in H_\Z$ such that 
\\ 
\begin{itemize}
\item[a)] $h$ corresponds to $f$ under the isomorphism $Q: H_\Z\to H_\Z^*$.
\\
\item[b)] $H_\Z\cong <\lambda v>\oplus <h>^\perp$, 
where
\[
<h>^\perp = \{w\in H_{\Z}\,| \, Q(w,h)=0\}.
\]
\end{itemize}
\end{lem}
\ \\

As a consequence,  given a complete flag $V_\bullet \stackrel{def}{=} 0\subset V_1\subset\dots\subset V_r=V$ one has the following lemma, in the spirit of lemma I.B.2 of
 \cite{GGK}. 
\\ \\
\begin{lem} \label{ada}
With the notation as above, there exist an integral basis $\{e_1,\dots, e_r\}$ of $H_\Z$ adapted to the flag $V_\bullet$, i.e such that $<e_1,\dots, e_j>=V_j$.
\end{lem}
\ \\
Which generalizes in an obvious way to partial flags .
\ \\ \ \\
Following the ideas on \cite{GGK}, we now proceed to show the existence of a canonical integral representation for the unimodular form $Q$, under certain hypotesis on the monodromy. 
\\ 
\begin{lem}
\label{lem:ortogonal}
If $Q$ is unimodular symplectic and $N\in\mathcal G_\Q$ is nilpotent, then
\\
$\Ker N^i \subset (\im N^i)^\perp $ for $ i \in \{1,2,3 \}$.
\end{lem}

\pf Let $w\in\Ker N^3$. Then by equation (\ref{rem:polarization}), for any $u$ one has
\[
Q\left(w, N^3(u)\right) = - Q\left(N(w), N^2(u)\right) = Q\left(N^2(w), N(u)\right) = -Q(N^3(w),u)=0.
\]
The other cases follow similarly. \hfill\qed
\\ \\
In what follows we shall denote by $a_{i,j}\stackrel {def} = Q(e_i,e_j)$.

\begin{remark}
    If $N\in \mathfrak x^3_r$ and $W_0\subset \dots \subset W_6=H_{\mathbb Q}$
    is the corresponding monodromy weight filtration, then $W_4=W_0^\perp$ and $W_3=W_2^\perp$, as follows from remark \ref{rem:Morrison} together with lemma \ref{lem:ortogonal}, since $\dim W_4=2n-1=\dim W_0^\perp$ and $\dim W_3=2n-r=\dim W_2^\perp$ by theorem \ref{thm:LMHS}.1. Moreover, if $r=n$, then $W_3=W_2^\perp=W_2$.
\end{remark}

\begin{prop} \label{prop:Qcanonical-a}
Let $Q$ be a unimodular symplectic form and assume that there is a filtration
\[W_\bullet : W_0=W_1\subset W_2=W_3\subset W_4=W_5\subset W_6=V\]
with
\[
\dim W_0 = 1,\quad \dim W_2= n, \quad \dim W_4= 2n-1,\quad\dim W_6=2n
\]
and
\begin{align*}
W_0^\perp = W_4 \cr
W_2^\perp = W_2.
\end{align*}
\ \\
Then we may choose an integral basis of $H_\Z$, adapted to the partial flag $W_\bullet$, so that
\begin{align*}
Q=\begin{pmatrix}
0 & J_n \cr
-J_n & 0
\end{pmatrix}
\end{align*}
where $J_n$ is as in \S 1.
\end{prop}

\begin{proof}
Let $\{e_1,\dots, e_{2n}\}$ be an integral basis of $H_{\mathbb Z}$ adapted to the partial flag 
\[
W_\bullet : W_0=W_1\subset W_2=W_3\subset W_4=W_5\subset W_6.
\] 
Since $W_4=W_0^\perp$ and $W_2=W_2^\perp$, the matrix representing $Q$ with respect to this basis has the form
\[
Q=\begin{pmatrix}
0 & R \cr
-\,^tR & S
\end{pmatrix},
\]
 where 
 $R=\begin{pmatrix}
0 & \dots & 0 & a_{1,2n} \cr
a_{2,n+1} & \dots & a_{2, 2n-1} & a_{2,2n} \cr
\vdots &  & \vdots & \vdots \cr
a_{n, n+1} & \dots & a_{n, 2n-1} & a_{n,2n} 
 \end{pmatrix}\in M_{n\times n}(\mathbb Z)$ 
 and $S=-\,^tS\in M_{n\times n}(\mathbb Z)$.
 \\ \\
 Since $Q$ is unimodular, one has $1=\det Q = (-1)^{2n}(\det R)^2 =  a_{1,2n}^2 (\det R')^2$ where
 \[
 R' =\begin{pmatrix} 
 a_{2,n+1} & \dots & a_{2, 2n-1}  \cr
\vdots &  & \vdots  \cr
a_{n, n+1} & \dots & a_{n, 2n-1}
 \end{pmatrix}.
 \]
 Replacing $e_1$ by $-e_1$ and $e_2$ by $-e_2$ if necessary, we can assume that $a_{1,2n}=1$ and $1=\det R'$, therefore $R'\in SL_{n-1}(\mathbb Z)$. 
 Under this assumption, replacing $e_j$ by $e_j-a_{j,2n}e_1$ for every $2\le j\le n$, we still get an integral basis for $H_{\mathbb Z}$, adapted to the partial flag
 $W_\bullet$ with the property that $a_{j,2n}=0$ for all $2\le j\le n$.
 Let
 \[
 U\stackrel{def}{=}\,^t(R'^{-1})J_{n-1}=\begin{pmatrix}
 u_{2,n+1} & \dots & u_{2, 2n-1}  \cr
\vdots &  & \vdots  \cr
u_{n, n+1} & \dots & u_{n, 2n-1}
 \end{pmatrix}\in GL_{n-1}(\mathbb Z).
 \]
 
Further replacing this new $e_j$ by
 \[
 e_j'=\sum_{i=2}^n u_{i,n+j-1}e_i
 \]
 for $2\le j\le n$, produces an integral basis for $H_{\mathbb Z}$, adapted to $W_\bullet$, such that 
 \[
 Q(e_j', e_{n+t})=\left\{\begin{matrix} 1 & \text{if} & t=n-j+1\cr
 0 & & \text{otherwise,}\end{matrix}\right. 
 \]
 since $\,^tUR'=J_{n-1}$, i.e., the matrix representing $Q$ with respect to this new integral basis, adapted to $W_\bullet$, has the form
 \[
 Q=\begin{pmatrix}
 0 & J_n \cr
 -J_n & S'
 \end{pmatrix}
 \]
 for some $S'\in M_{n\times n}(\mathbb Z)$. Finally, writing  $e_{2n}'= e_{2n}$ and recursively replacing $e_{2n-j}$ by 
 \[
 e_{2n-j}'=e_{2n-j} - \sum_{0\le i< j} Q(e_{2n-j}, e_{2n-i}') e_{i+1}
 \]
  for $1\le j\le n-1$, in a symplectic Gramm-Schmidt process,  we get a new integral basis of $H_{\mathbb Z}$, adapted to $W_\bullet$, satisfying
 \[
 Q(e_{2n-s}', e_{2n-r}')=0
 \] 
 for all $0\le r\le s<n$. $\hfill \text{ }$
\end{proof}

\begin{prop} \label{prop:Qcanonical-b}
Let $Q$ be a unimodular symplectic form and assume that there is a filtration
\[W_\bullet : W_0=W_1\subset W_2\subset W_3\subset W_4=W_5\subset W_6=V\]
with
\[
\dim W_0 = 1,\quad \dim W_2= r<n,\quad \dim W_3=2n-r, \quad \dim W_4= 2n-1,\quad\dim W_6=2n
\]
and
\begin{align*}
W_0^\perp = W_4 \cr
W_2^\perp = W_3.
\end{align*}
\ \\
Then we may choose an integral basis of $H_\Z$, adapted to the partial flag $W_\bullet$, so that
\begin{align*}
Q=\begin{pmatrix}
0 & J_n \cr
-J_n & 0
\end{pmatrix}
\end{align*}
where $J_n$ is as before.
\end{prop}

\begin{proof} 
We may assume $r<n$ since the case $r=n$ has already been discussed in proposition \ref{prop:Qcanonical-a}. In this situation, there exist a maximal isotropic space $L=L^\perp$ such that $W_2\subset L\subset W_3=W_2^\perp$.
\\
Let $\{e_1,\dots, e_{2n}\}$ be an integral basis of $H_{\mathbb Z}$ adapted to the partial flag
\[
L_\bullet : W_0=W_1\subset W_2\subset L\subset W_3\subset W_4=W_5\subset W_6
\]
Since $W_0^\perp = W_4$, $W_2^\perp = W_3$ and $L^\perp=L$, the matrix representing $Q$ with respect to this basis is of the form
\[
Q=\begin{pmatrix}
0 & R \cr
-\,^tR & S
\end{pmatrix}, \quad \text{where} \quad  R=\begin{pmatrix}
 0 & X \cr
 Y & Z
 \end{pmatrix}\in M_{n\times n}(\mathbb Z),
 \]
 
 \[
 X\in M_{r\times r}(\mathbb Z), \quad Y\in M_{(n-r)\times (n-r)}(\mathbb Z),\quad  Z\in M_{(n-r)\times r}(\mathbb Z)
 \]
 and
 \[
 X=\begin{pmatrix}
 0 & a_{1,2n} \cr
 X' & \mathbf a \cr
 \end{pmatrix}
 \]
 with $X'\in M_{(r-1)\times (r-1)}(\mathbb Z)$ and $\mathbf a \in M_{(r-1)\times 1}(\mathbb Z)$.
\\ \\

Since $Q$ is unimodular, then 
\[
1=\det\, Q= (-1)^{2n}(\det R)^2 = \left((-1)^{n-r}\det Y \det X\right)^2 = (\det Y)^2(\det X')^2 a_{1,2n}^2,
\]
replacing $e_1$ by $-e_1$, $e_2$ by $-e_2$ and $e_{r+1}$ by $-e_{r+1}$ if necessary, we can assume, w.l.o.g.  that
\[
a_{1,2n}= \det X' = \det Y = 1.
\]
In particular $X'\in SL_{r-1}(\mathbb Z)$ and $Y\in SL_{(n-r)}(\mathbb Z)$. As before, replacing $e_j$ by $e_j - a_{j,2n}e_1$ for $2\le j\le r$, we can further assume that 
$\mathbf a=0$.
\\ \\
Consider now the change of basis of $H_{\mathbb Z}$ defined by the matrix
\[
M=\begin{pmatrix}
\mathbb I_n & 0 & 0 & 0\cr
0 & Y^{-1} J_{n-r} & 0 & 0 \cr
0 & 0 & (X')^{-1} J_{r-1} & 0 \cr
0 & 0 & 0 & 1
\end{pmatrix}.
\]
It is clear that the new basis is still adapted to the partial flag $L_\bullet$ and moreover, an easy computation shows that
\[
\, ^t M Q M = \begin{pmatrix}
0 & R' \cr
-\, ^tR' & S'
\end{pmatrix}\quad\quad\text{where}\quad\quad R=\begin{pmatrix} 0 & J_r \cr J_{n-r}  & Z'\end{pmatrix}
\]

 for some 
 \[
 Z'=\begin{pmatrix}
 b_{r+1, 2n-r+1} & \dots & b_{r+1, 2n} \cr
 \vdots & & \vdots \cr
 b_{n, 2n-r+1} & \dots & b_{n, 2n}
 \end{pmatrix} \in M_{(n-r)\times r}(\mathbb Z).
 \]
A further change of basis given by $e_{r+j}''=e_{r+j}'- \sum_{t=1}^{r} b_{r+j, 2n-r+t} e_{r+1-t}'$ for $1\le j\le n-r$ (where $e_1'=e_1$) produces yet another integral basis of $H_{\mathbb Z}$, adapted to $L_\bullet$ (and therefore also adapted to $W_\bullet$) such that $Q$ is represented by a matrix of the form 
$Q=\begin{pmatrix} 0 & J_n \cr -J_n & S'' \end{pmatrix}$. Finally, writing $e_{2n}' = e_{2n}$ and recursively replacing
${\displaystyle 
e_{2n-j}' = e_{2n-j} - \sum_{i=0}^{j-1} Q(e_{2n-j}, e'_{2n-i}) e_{i+1}
}
$
for $1\le j<n$, produces the desired integral basis. $\hfill \text{ }$
\end{proof}

\begin{remark}
If $N\in\mathfrak x_r^2$ and $0=W_0\subset W_1\subset W_2\subset W_3\subset W_4\subset W_5=V$ is the monodromy weight filtration, then
$W_4=W_1^\perp$ and $W_3=W_2^\perp$ by lemma \ref{lem:ortogonal}, since $\dim W_1=2$ and $\dim W_2= r-1$, while $\dim W_3=2n-r+1$ and
$\dim W_4=2n-2$.
\end{remark}

\begin{prop}
Let $Q$ be a unimodular symplectic form and assume that there is a filtration
\[
W_\bullet: \quad 0\subset W_1\subset W_2\subset W_3\subset W_4\subset W_5=H_{\mathbb Q}
\]
such that $W_4=W_1^\perp$ and $W_3=W_2^\perp$ and
\[
\dim W_1 = 2, \quad\quad \dim W_2= r-1, \quad\quad \dim W_3=2n-r+1, \quad\quad \dim W_4 = 2n-2.
\]
Then there exist an integral basis of $H_{\mathbb Q}$, adapted to the partial flag $W_\bullet$ and such that the matrix representing $Q$ with respect to this basis 
is of the form
\[
Q=\begin{pmatrix} 0 & J_n \cr -J_n & 0 \end{pmatrix},
\]
where $J_n$ is as before.
\end{prop}
\ \\
\begin{proof}
As in the previous proposition, there exists a maximal isotropic space $L=L^\perp$ such that $W_2\subset L\subset W_3$. Let
$\{e_1,\dots, e_{2n}\}$ be an integral basis of $H_{\mathbb Q}$ adapted to the flag $W_1\subset W_2\subset L\subset W_3\subset W_4\subset W_5$. Then the matrix
representing $Q$ with respect to this basis is of the form
\[
Q=\begin{pmatrix} 0 & R \cr -R & S\end{pmatrix}
\]
where
\[
R =\begin{pmatrix} 0 & X\cr Y & Z\end{pmatrix}\in M_{n\times n}(\mathbb Z), \quad
X =\begin{pmatrix}0 & X'\cr X'' & E \end{pmatrix} \in M_{(n-r+1)\times(n-r+1)}(\mathbb Z), \quad X'\in M_{2\times 2}(\mathbb Z),
\]
$X''\in M_{(n-r-1)\times (n-r-1)}(\mathbb Z), \quad Y\in M_{(r-1)\times(r-1)}(\mathbb Z)\quad \text{and}\quad 
Z\in M_{(r-1)\times (n-r+1)}(\mathbb Z)$.
\\ \\
The unimodularity of $Q$ implies the unimodularity of $R, X', X''$ and $Y$ and the rest follows as in the previous proposition. $\hfill \text{ }$
\end{proof}

\begin{remark}
If $N\in\mathfrak x_r^{1,\epsilon}$ (with $\epsilon=0$ or $1$), then the associated monodromy weight filtration is of the form
$0=W_1\subset W_2\subset W_3\subset W_4=V$ with $\dim W_2= r+(-1)^{\epsilon+1}$, $\dim W_3= 2n-r+(-1)^\epsilon$ and
$W_3=W_2^\perp$. 
\end{remark}

\begin{prop}
Let $Q$ be a unimodular symplectic form and assume that there there is a filtration
\[
0\subset W_2\subset W_3\subset W_4=V
\]
with 
$\dim W_2 = a<n$, $\dim W_3= 2n-a$ and $W_2^\perp = W_3$.
Then there exist an integral basis of $H_\Z$ adapted to the partial flag $W_\bullet$, so that
\[
Q=\begin{pmatrix} 0 & J_n \cr
-J_n & 0\end{pmatrix}.
\]
\end{prop}

\begin{proof}
As before, there exist a maximal isotropic space $L=L^\perp$ such that $W_2\subset L\subset W_3$ and let $\{e_1,\dots, e_{2n}\}$ be an integral basis of $H_{\mathbb Z}$ adapted to the flag $0\subset W_2\subset L\subset W_3\subset W_4=V$. Then the matrix representing $Q$ with respect to this basis is of the form
\[
Q=\begin{pmatrix} 0 & R \cr -R & S\end{pmatrix}
\]
where
\[
R =\begin{pmatrix} 0 & X\cr Y & Z\end{pmatrix}\in M_{n\times n}(\mathbb Z)
\]
and $X\in M_{a\times a}(\mathbb Z)$, $Y\in M_{(n-a)\times (n-a)}(\mathbb Z)$ and $Z\in M_{(n-a)\times a}(\mathbb Z)$. The modularity of $Q$ implies that of $R$ and therefore also the modularity of $X$ and $Y$, so we can change the basis of $W_2$ as prescribed by $K=\,^t(X^{-1})J_a$, etc. $\hfill \text{ }$
\end{proof}
\ \\ 
As a conclusion, if $Q$ is unimodular it is always possible to construct an integral basis adapted to the weight filtration and such that the matrix representing $Q$ with respect to that basis is of the form
${\displaystyle Q= \begin{pmatrix} 0 & J_n \cr -J_n & 0\end{pmatrix}}$. The more subtle question of the existence of a \emph{canonical} integral representations of the period matrix in case $Q$ is unimodular is being explored by Humberto Martinez and is therefore omitted here.
\\ \\

\section*{Acknowledgments}

The authors want to thank Humberto Martinez and Genaro Hernandez for pointing out an error on a previous version of Theorem 11.

\bibliographystyle{plain}
\renewcommand\refname{References}

{}

\end{document}